\documentclass[11pt]{amsart}
\usepackage{amsmath,amssymb,amscd,array, mathrsfs }

\usepackage{amsmath,amscd,amssymb,amsthm,array}
\usepackage{color}

\usepackage{amsmath,amssymb,mathrsfs,amsthm, tikz-cd,mathrsfs}
\usepackage{comment}
\def\url#1{\expandafter\s

\tring\csname #1\endcsname}

\def\mmat #1,#2,#3,#4,{\text{\small\arraycolsep=3pt $
\begin{pmatrix}#1&#2\\#3&#4\end{pmatrix}$}}

\usepackage{hyperref}
\usepackage{capt-of}

\usepackage{multirow}
\usepackage[all]{xy}

\usepackage{comments}
\newComments\SBe{Said}{blue}
\newComments\SBo{Sofiane}{blue}
\newComments\AM{Nacer}{blue}
\newComments\DL{DL}{red}
\newComments\QEh{QEh}{blue}

\def\mmat #1,#2,#3,#4,{\text{\small\arraycolsep=3pt $
\begin{pmatrix}#1&#2\\#3&#4\end{pmatrix}$}}

\usepackage{lscape}
\usepackage{tikz-cd}
\usepackage{enumerate}

\usepackage{DLdef1}
\usepackage{multicol}

\def\mmat #1,#2,#3,#4,{\text{\small\arraycolsep=3pt $
\begin{pmatrix}#1&#2\\#3&#4\end{pmatrix}$}}

\renewcommand {\ssbegin}[2][*]
 {\refstepcounter{subsection}%
\if#1*
\addcontentsline{toc}{subsection}{\thesubsection.\hspace*{1pc} #2}%
\else
\addcontentsline{toc}{subsection}{\thesubsection.\hskip 1pc #2. #1}%
\fi
 \def \secno {\gdef \secno {}{\ssecfont
\thesubsection.\hskip 2ex}%
 }%
 \begin{#2}}

\renewcommand {\sssbegin}[2][*]
 {\refstepcounter{subsubsection}
\if#1*
\addcontentsline{toc}{subsubsection}{\thesubsubsection.\hskip 1pc #2}%
\else
\addcontentsline{toc}{subsubsection}{\thesubsubsection.\hskip 1pc #2. #1}
\fi
 \def \secno {\gdef \secno {}{\ssecfont \thesubsubsection.\hskip 2ex}%
 }%
 \begin{#2}}

\renewcommand {\parbegin}[2][*]
 {\refstepcounter{paragraph}
\if#1*
\addcontentsline{toc}{paragraph}{\theparagraph.\hskip 1pc #2}%
\else
\addcontentsline{toc}{paragraph}{\theparagraph.\hskip 1pc #2. #1}
\fi
 \def \secno {\gdef \secno {}{\ssecfont \theparagraph.\hskip 2ex}%
 }%
 \begin{#2}}

\rmnameii{etr}{etr}
\rmnameii{evv}{ev}

\newcommand{\R}{{\mathbb{R}}}

\newcommand{\g}{\mathfrak{g}}
\newcommand{\im}{\operatorname{Im}}
\newcommand{\Ll}{{\mathrm{L}}}
\newcommand{\Rr}{{\mathrm{R}}}

\newcommand{\prs}{\langle\cdot,\cdot\rangle}

\newcommand{\esp}{\quad\mbox{and}\quad}
\begin{document}

\title[Flat metrics of index 3 on nilpotent Lie groups]{Flat left-invariant
pseudo-Riemannian metrics of index 3 on nilpotent Lie groups}

\author{Sofiane Bouarroudj}
\address{Division of Science and Mathematics, New York University Abu Dhabi, P.O. Box 129188, Abu Dhabi, United Arab Emirates.}
\email{sofiane.bouarroudj@nyu.edu}

\author{Hamza El Ouali}
\address{Division of Science and Mathematics, New York University Abu Dhabi, P.O. Box 129188, Abu Dhabi, United Arab Emirates.}
\email{he2317@nyu.edu}





\thanks{S. B. and H. E. O. were supported by the grant   NYUAD-065}

\keywords{Flat pseudo-Riemannian Lie groups;
nilpotent Lie algebras; left-invariant metrics;
Levi-Civita product; double extensions;
totally isotropic ideals.}

\subjclass[2020]{53C50; 17B30; 22E25; 17D25}

 \maketitle


\begin{abstract}
Flat left-invariant pseudo-Riemannian metrics of index $s$ on simply connected
nilpotent Lie groups correspond to simply transitive isometric actions of
nilpotent groups on the pseudo-Euclidean space $\mathbb R^{s,n-s}$. For \(s=0\), Milnor showed that every nilpotent Lie group admitting a flat left-invariant Riemannian metric is abelian. For $s=1$
and $s=2$, Aubert--Medina and Boucetta--Lebzioui showed that the Lie algebras
of such groups are obtained from abelian Riemannian Lie algebras by successive
double extensions; the key point is that every central vector orthogonal to
the center is parallel. We show, by a six-dimensional example, that this
property fails for $s=3$. Nevertheless, we prove that for a non-abelian
nilpotent Lie group with a flat left-invariant metric of signature $(3,n-3)$,
$n\geq 6$, the center of the Lie algebra is degenerate and contains a nonzero
parallel vector orthogonal to it. Consequently, these Lie algebras are
obtained from abelian Riemannian Lie algebras by three successive double
extensions.
\end{abstract}

\section{Introduction}
Let $G$ be a connected and simply connected Lie group
with Lie algebra $\g$. A left-invariant
\emph{pseudo-Riemannian metric} on $G$ is uniquely
determined by a non-degenerate symmetric bilinear
form $\langle\cdot,\cdot\rangle$ on $\g$.
Throughout this paper, the \emph{signature} $(s,n-s)$
of such a metric indicates that its \emph{index}
is $s$, namely, the number of negative eigenvalues
of the metric, counted with multiplicity.
In particular, Riemannian and Lorentzian metrics
correspond to indices $0$ and $1$, respectively.

A left-invariant pseudo-Riemannian metric is said
to be \emph{flat} if its Levi-Civita connection
has vanishing curvature. Equivalently, the
associated Levi-Civita product defines a
\emph{left-symmetric algebra} structure on $\g$,
whose left multiplications are skew-symmetric
with respect to the metric. In this case,
$(\g,\langle\cdot,\cdot\rangle)$ is called a
\emph{flat pseudo-Riemannian Lie algebra}. 
We denote by $\mathrm L_x$ and $\mathrm R_x$ the left and right
multiplications of the Levi-Civita product. Geometrically, flat left-invariant
metrics of index $s$ on simply connected nilpotent Lie groups correspond to
simply transitive isometric actions of nilpotent groups on the
pseudo-Euclidean space $\mathbb R^{s,n-s}$, which is one reason for the
sustained interest in their classification.

In the Riemannian setting, Milnor~\cite{milnor}
obtained a complete characterization of Lie groups
admitting flat left-invariant Riemannian metrics.
More precisely, he showed that a Lie group $G$
admits such a metric if and only if its Lie algebra
$\g$ admits an orthogonal decomposition
$\g=\mathfrak b\oplus\mathfrak u$, where
$\mathfrak b$ is an abelian subalgebra,
$\mathfrak u$ is an abelian ideal, and
$\operatorname{ad}_b$ is skew-symmetric
with respect to the metric for every
$b\in\mathfrak b$. In particular, every
nilpotent Lie group admitting a flat
left-invariant Riemannian metric is abelian.

The situation changes considerably when the
metric is indefinite. In their fundamental
work~\cite{AM}, Aubert and Medina investigated
flat pseudo-Riemannian Lie groups and introduced
the double extension procedure, which allows one
to construct flat pseudo-Riemannian Lie algebras
from lower-dimensional ones. A flat pseudo-Riemannian Lie algebra is obtained in this way as soon as its
Levi-Civita algebra has a one-dimensional totally isotropic two-sided ideal
whose orthogonal is also a two-sided ideal; a vector
$z\in Z(\g)\cap Z(\g)^{\perp}$ spans such an ideal as soon as
$\mathrm L_z=\mathrm R_z=0$. In particular,
they proved that every flat Lorentzian nilpotent
Lie algebra can be obtained by a double extension
of an abelian Riemannian Lie algebra. Consequently,
such Lie algebras are at most three-step nilpotent.
A complete classification of flat Lorentzian
nilpotent Lie algebras was subsequently obtained
by Bajo, Benayadi and Lebzioui~\cite{BBL}.

The case of signature $(2,n-2)$ was investigated
by Boucetta and Lebzioui~\cite{BL}. They proved
that the center of every  flat
nilpotent non-abelian pseudo-Riemannian Lie algebra of this
signature is degenerate and that every element
$z\in Z(\g)\cap Z(\g)^\perp$ satisfies
$\Ll_z=\Rr_z=0$. Using the double extension
procedure of Aubert and Medina, they showed
that every such Lie algebra can be obtained
by a double extension of a flat Lorentzian
nilpotent Lie algebra. Thus, these Lie algebras
arise from abelian Riemannian Lie algebras
through two successive double extensions.
More recently, Boucetta, El Ouali and
Lebzioui~\cite{BEL} established that every
flat  pseudo-Riemannian nilpotent Lie algebra
of signature $(2,n-2)$ is at most five-step
nilpotent. They also investigated flat
left-invariant metrics of index two on
filiform Lie groups.


It is natural to ask whether this picture persists in higher index. The purpose of the present paper is to extend
the preceding structural results to flat
nilpotent pseudo-Riemannian Lie algebras
of signature $(3,n-3)$, where $n\geq 6$.
Our first main result establishes that the
center of every non-abelian Lie algebra
in this class is necessarily degenerate.

\ssbegin{Theorem}\label{thm:intro-center}
Let $G$ be a nilpotent non-abelian Lie group, equipped with a flat
left-invariant pseudo-Riemannian metric
$\langle\cdot,\cdot\rangle$ of signature $(3,n-3)$, where $n\geq 6$.
Then the center of its Lie algebra $\g$ is degenerate
with respect to the induced metric.
\end{Theorem}

An important difference from the lower-index
cases appears in the behavior of central
isotropic elements. Indeed, we construct
a six-dimensional flat nilpotent
pseudo-Riemannian Lie algebra admitting
a nonzero element
$z\in Z(\g)\cap Z(\g)^\perp$ such that
$\Ll_z=\Rr_z\neq 0$.
Nevertheless, we establish that there
always exists at least one nonzero central
isotropic element annihilating the
Levi-Civita product.

\ssbegin{Theorem}\label{thm:intro-ideal}
Let $G$ be as in Theorem~\ref{thm:intro-center}. Then there exists a nonzero element
$e\in Z(\g)\cap Z(\g)^\perp$ such that
$\Ll_e=\Rr_e=0$.
Consequently, $I=\R e$ is a one-dimensional
totally isotropic two-sided ideal of the
Levi-Civita algebra, and its orthogonal
complement $I^\perp$ is also a two-sided
ideal.
\end{Theorem}

This existence result allows us to apply
the double extension procedure of Aubert
and Medina and obtain an inductive
description of flat nilpotent
pseudo-Riemannian Lie algebras of index
three. More precisely, we establish the
following result.

\ssbegin{Theorem}\label{thm:intro-double}
Let $G$ be as in Theorem~\ref{thm:intro-center}. Then $(\g,\langle\cdot,\cdot\rangle)$ is a
double extension of a flat 
pseudo-Riemannian nilpotent Lie algebra of signature
$(2,n-4)$ by means of $(0, D, \xi, b_0)$. Consequently, it can be obtained
from an abelian Riemannian Lie algebra
by three successive double extensions.
\end{Theorem}

We also provide explicit six-dimensional
examples illustrating the double extension
construction, including examples arising
from abelian and non-abelian
lower-dimensional Lie algebras.

The paper is organized as follows.
In Section~\ref{S2}, we recall the basic
definitions and properties of flat
pseudo-Riemannian Lie algebras and prove
Theorem~\ref{thm:intro-center} on the
degeneracy of the center.
In Section~\ref{S3}, we investigate
central isotropic elements, construct a
six-dimensional example showing that
the annihilation property known in
lower index does not extend to index
three, and prove
Theorem~\ref{thm:intro-ideal}.
Finally, in Section~\ref{S4}, we recall
the double extension procedure of
Aubert and Medina, establish
Theorem~\ref{thm:intro-double},
and present several explicit examples.


Throughout this paper, a pseudo-Euclidean 
vector space is a finite-dimensional real
vector space $E$ endowed with a non-degenerate
symmetric bilinear form $\prs$.
We say that $\prs$ has signature $(s,n-s)$
if $\dim E=n$ and there exists a basis of $E$
in which its Gram matrix is
$\operatorname{diag}(-I_s,I_{n-s})$.
The integer $s$ is called the index of
$\prs$. In particular, the form is called
Euclidean when $s=0$ and Lorentzian when
$s=1$.

Let $(E,\prs)$ be a pseudo-Euclidean 
vector space of signature $(s,n-s)$.
A vector $x\in E$ is called isotropic
if $\langle x,x\rangle=0$.
A family $(a_1,\ldots,a_p)$ of vectors
in $E$ is called orthogonal if
$\langle a_i,a_j\rangle=0$ whenever
$i\neq j$. An orthonormal basis of $E$
is an orthogonal basis $(e_1,\ldots,e_n)$
such that $\langle e_i,e_i\rangle=\pm1$
for every $i$.

Put $q=\min(s,n-s)$, called the Witt index of $\langle \cdot , \cdot \rangle$. A Witt basis of $E$ is a basis of the form 
$
(e_1,\ldots,e_q,
\bar e_1,\ldots,\bar e_q,
f_1,\ldots,f_{n-2q})
$
such that the only nonzero pairings are
\[
\langle e_i,\bar e_j\rangle=\delta_{ij},
\qquad
\langle f_i,f_j\rangle
=\varepsilon\delta_{ij},
\]
where $\varepsilon=1$ if $s\leq n-s$
and $\varepsilon=-1$ if $s>n-s$.
When $n=2q$, the vectors $f_j$ are absent.

For any subspace $F$ of $E$, its orthogonal
complement is defined by
$
F^\perp
=\{x\in E:\langle x,y\rangle=0
\text{ for all }y\in F\}.$ The subspace $F$ is called
\emph{non-degenerate} if
$F\cap F^\perp=\{0\}$,
\emph{degenerate} if
$F\cap F^\perp\neq\{0\}$,
and \emph{totally isotropic} if
$\langle x,y\rangle=0$
for all $x,y\in F$.
In particular, $F$ is totally isotropic
if and only if $F\subseteq F^\perp$. By the non-degeneracy of $\prs$, we have
$
\dim F+\dim F^\perp=\dim E.$ Moreover, every totally isotropic
subspace has dimension at most $q$.
Consequently, for every subspace
$F\subseteq E$, we have
$
\dim(F\cap F^\perp)\leq q.
$

Finally, for every endomorphism
$f:E\to E$, we denote by $f^*$
its adjoint with respect to $\prs$,
uniquely determined by $
\langle f(x),y\rangle
=\langle x,f^*(y)\rangle$,
for all $x,y\in E$.


\section{Degeneracy of the center of flat
 pseudo-Riemannian nilpotent non-abelian Lie algebras
of index three}\label{S2}

Let \(G\) be a connected and simply connected Lie group with identity element \(1_G\). We denote by \(\mathfrak g=T_{1_G}G\) its Lie algebra, whose Lie bracket is induced by the bracket of left-invariant vector fields on \(G\).

A pseudo-Riemannian metric $\mathbf{g}$ on $G$
is said to be left-invariant if
$(l_a)^*\mathbf{g}=\mathbf{g}$ for every $a\in G$,
where $l_a:G\to G$ denotes left translation
by $a$. Such a metric is uniquely determined
by its value at the identity, which defines
a non-degenerate symmetric bilinear form
$\langle\cdot,\cdot\rangle$ on $\g$.
The pair $(\g,\langle\cdot,\cdot\rangle)$
is called a pseudo-Riemannian Lie algebra.
When the bilinear form is positive definite,
the pair is called a Riemannian Lie algebra.

The Levi-Civita connection associated with
a left-invariant pseudo-Riemannian metric
induces a unique bilinear product
$\cdot:\g\times\g\to\g$, called the
Levi-Civita product, characterized by
the Koszul formula
\begin{equation}\label{lv}
2\langle x\cdot y,z\rangle
=\langle[x,y],z\rangle
-\langle[y,z],x\rangle
+\langle[z,x],y\rangle,
\end{equation}
for all $x,y,z\in\g$.
Equivalently, this product is uniquely
determined by the torsion-free and
metric-compatibility identities
\[
x\cdot y-y\cdot x=[x,y],
\qquad
\langle x\cdot y,z\rangle
+\langle y,x\cdot z\rangle=0.
\]

For each $x\in\g$, we denote by
$\Ll_x$ and $\Rr_x$ the left and right
multiplication operators associated with
the Levi-Civita product, respectively:
\[
\Ll_x(y)=x\cdot y,\qquad
\Rr_x(y)=y\cdot x, \quad \text{ for all } y\in \g.
\]
The metric-compatibility identity implies
that every $\Ll_x$ is skew-symmetric with
respect to $\langle\cdot,\cdot\rangle$.

A pseudo-Riemannian Lie algebra is said
to be flat if the curvature tensor of
its Levi-Civita connection vanishes
identically. This is equivalent to
\begin{equation}\label{flat}
[\Ll_x,\Ll_y]=\Ll_{[x,y]},
\end{equation}
for all $x,y\in\g$. In this case, the
Levi-Civita product satisfies the
left-symmetric identity
\[
(x\cdot y)\cdot z-x\cdot(y\cdot z)
=(y\cdot x)\cdot z-y\cdot(x\cdot z).
\]
In particular, the left-symmetric identity
also yields
\begin{equation}\label{eq:flat-identities}
\Rr_{x\cdot y}-\Rr_y\circ\Rr_x
=[\Ll_x,\Rr_y],
\end{equation}
for all $x,y\in\g$.

Recall that the center of $\g$ is
\[
Z:=Z(\g)
=\{z\in\g:[z,x]=0
\text{ for every }x\in\g\}.
\]
For every $z\in Z$, the torsion-free
identity implies $\Ll_z=\Rr_z$.
Moreover, the Koszul formula gives
\begin{equation}\label{eq:center-pairing}
\langle[x,y],z\rangle
=-2\langle\Ll_zx,y\rangle,
\end{equation}
for all $x,y\in\g$ and $z\in Z$.

When $\g$ is flat, the centrality of
$z\in Z$ and \eqref{flat} imply
$[\Ll_z,\Ll_x]=0$ for every $x\in\g$.
Together with the Koszul formula, these
relations yield, for all $z,z'\in Z$
and $x,y\in\g$,
\begin{equation}\label{central-relations}
\begin{gathered}
z\cdot z'=0,\quad
\Ll_z=\Rr_z,\quad
\Ll_z\circ\Ll_{z'}=0,\quad
z\cdot(x\cdot y)=x\cdot(z\cdot y).
\end{gathered}
\end{equation}

Recall also that a Lie algebra $\g$
is nilpotent if its lower central series,
defined by $\g^1=\g$ and
$\g^{k+1}=[\g,\g^k]$, terminates at zero.
Equivalently, by Engel's theorem,
every adjoint operator $\operatorname{ad}_x$
is nilpotent.

Throughout the remainder of this paper, we work
with flat pseudo-Riemannian nilpotent Lie algebras.
Recall that the Levi-Civita product of such a
Lie algebra is left-symmetric. Since $\g$ is
nilpotent, it is unimodular. Moreover, every
$\Ll_x$ is skew-symmetric, so
$\operatorname{tr}\Ll_x=0$. Consequently,
\[
\operatorname{tr}\Rr_x
=\operatorname{tr}\Ll_x
-\operatorname{tr}\operatorname{ad}_x=0
\]
for every $x\in\g$.
By Segal's criterion~\cite{Segal}, the
Levi-Civita left-symmetric algebra is complete,
and hence every $\Rr_x$ is nilpotent.
Furthermore, by Scheuneman's theorem
(see, e.g., \cite{Kim}), every $\Ll_x$ is also
nilpotent.
Thus, for every $x\in\g$, both
$\Ll_x$ and $\Rr_x$ are nilpotent
endomorphisms.

We shall use the following elementary
properties throughout the paper.

\ssbegin{Lemma}\label{skew-sy}
Let $(E,\langle\cdot,\cdot\rangle)$ be a
pseudo-Euclidean vector space.
Every skew-symmetric endomorphism of $E$
has even rank. In particular, if $A$ is
skew-symmetric and $\dim\operatorname{Im}A\leq 1$,
then $A=0$.
\end{Lemma}

\begin{proof}
Let $A$ be a skew-symmetric endomorphism of $E$. Define a bilinear form by 
$\omega_A(x,y)=\langle Ax,y\rangle$.
Since $A$ is skew-symmetric, $\omega_A$ is alternating.

We show that $\omega_A$ has even rank.
If $\omega_A=0$, the claim is immediate.
Otherwise, choose $u,v\in E$ so that
$\omega_A(u,v)\neq 0$.
The restriction of $\omega_A$ to
$P=\operatorname{span}\{u,v\}$ is nondegenerate, Consequently,
$E=P\oplus P^{\perp_{\omega_A}}$, and hence
\[
\operatorname{rank}\omega_A
=2+\operatorname{rank}
\bigl(\omega_A|_{P^{\perp_{\omega_A}}}\bigr).
\]
Applying the same argument inductively to the
restriction of $\omega_A$ shows that
$\operatorname{rank}\omega_A$ is even.

Finally, the nondegeneracy of
$\langle\cdot,\cdot\rangle$ implies
$\operatorname{rank}\omega_A=\operatorname{rank}A$.
Thus $A$ has even rank. In particular,
$\operatorname{rank}A\leq 1$ forces
$\operatorname{rank}A=0$, and therefore $A=0$.
\end{proof}

\ssbegin{Lemma}[\cite{BL}]\label{lem-codim}
Let $\mathfrak g$ be a nilpotent Lie algebra,
and let $\mathfrak a$ \textup{(}resp. $\mathfrak h$\textup{)} be
a Lie subalgebra of codimension one \textup{(}resp. 
an ideal of codimension two\textup{)}.
Then
$
[\mathfrak g,\mathfrak g]\subseteq\mathfrak a$
 \textup{(}resp. $
[\mathfrak g,\mathfrak g]\subseteq\mathfrak h$\textup{)}.
\end{Lemma}

\ssbegin{Lemma}[\cite{BL}]\label{lem-codim}
Let $\mathfrak g$ be a nilpotent Lie algebra,
and let $\mathfrak a$ \textup{(}resp. $\mathfrak h$\textup{)} be
a Lie subalgebra of codimension one \textup{(}resp. 
an ideal of codimension two\textup{)}.
Then
$
[\mathfrak g,\mathfrak g]\subseteq\mathfrak a$
 \textup{(}resp. $
[\mathfrak g,\mathfrak g]\subseteq\mathfrak h$\textup{)}.
\end{Lemma}

\ssbegin{Theorem}\label{frist-main}
Let $G$ be a  nilpotent non-abelian Lie group, equipped with a flat
left-invariant pseudo-Riemannian metric
$\langle\cdot,\cdot\rangle$ of signature $(3,n-3)$, where $n\geq 6$.
Then the center of its Lie algebra $\g$ is degenerate
with respect to the induced metric, that is,
\[
Z\cap Z^\perp\neq\{0\}.
\]
\end{Theorem}

Let $(\mathfrak g,\langle\cdot,\cdot\rangle)$ be a flat
pseudo-Riemannian Lie algebra of signature $(3,n-3)$. Following \cite{BL}, we introduce
the following subspaces of $\mathfrak g$:
\[
N=\bigcap_{z\in Z}\ker \Ll_z,
\quad
H=N^\perp,\quad\g_0=N\cap Z^\perp
\esp
S=Z\cap Z^\perp.
\]

\ssbegin{Lemma}\label{lem-spaces}
The following statements hold:
\begin{enumerate}
\item[$(i)$] $Z\subseteq N$ and
$H=\sum_{z\in Z}\operatorname{Im}\Ll_z$;
\item[($ii)$] $N$, $H$ and $\g_0$ are left ideals;
\item[$(iii)$] $H\subseteq \g_0$ and $H$ is totally isotropic;
\item[$(iv)$] $S+H$ is a totally isotropic left ideal;
\item[$(v)$] for all $u\in N$, $x\in\g$, and $z\in Z$,
$\langle u\cdot x,z\rangle
=\langle x\cdot u,z\rangle=0$.
\end{enumerate}
\end{Lemma}

\begin{proof}
Statements (i)--(iii) follow from Lemma~2.3
of \cite{BL}.

(iv) Since $S\subseteq Z\cap Z^\perp$,
$Z\subseteq N=H^\perp$, and $H$ is totally
isotropic, $S+H$ is totally isotropic.
Moreover, for $x\in\g$ and $s\in S$,
$x\cdot s=s\cdot x=\Ll_sx\in H$.
As $H$ is a left ideal, so is $S+H$.

(v) For $u\in N$, $x\in\g$, and $z\in Z$,
skew-symmetry, centrality and the fact that $L_z=R_z$ give
\[
\langle u\cdot x,z\rangle
=-\langle x,\Ll_zu\rangle=0,
\esp
\langle x\cdot u,z\rangle
=\langle\Ll_zu,x\rangle=0,
\]
since $\Ll_zu=0$.
\end{proof}

We now assume that
$(\g,\langle\cdot,\cdot\rangle)$
is a flat  nilpotent non-abelian
pseudo-Riemannian Lie algebra
of signature $(3,n-3)$, with $n\geq6$.
To prove Theorem~\ref{frist-main},
we argue by contradiction and suppose
that its center $Z$ is non-degenerate.

Set $r=\dim H$. We first consider the case
$r>0$. Put $V=Z^\perp$.
Since $Z$ is non-degenerate, we have
the orthogonal decomposition
$\g=Z\oplus V$.
The canonical projection
$\g\to\g/Z$ restricts to a vector
space isomorphism $V\simeq\g/Z$.
We equip $V$ with the Lie bracket
transported from $\g/Z$, namely,
\[
[u,v]_V=\operatorname{pr}_V([u,v]),
\quad \text{ for all } u,v\in V,
\]
where $\operatorname{pr}_V:\g\to V$
denotes the projection along $Z$.
Thus $(V,[\cdot,\cdot]_V)$ is a
nilpotent Lie algebra.
We denote its center by $C=Z(V)$.

Since $Z\subseteq N$, we have
$N=Z\oplus\g_0$, and consequently
\[
\operatorname{codim}_V\g_0
=\operatorname{codim}_{\g}N
=\dim H=r.
\]

\ssbegin{Lemma}\label{lem:center-dimension}
Assume that $Z$ is non-degenerate and $r>0$.
Then $\g_0$ is a Lie subalgebra of $V$,
$C\cap\g_0=\{0\}$, and
\begin{equation}\label{eq:center-dimension}
1\leq d:=\dim C<r.
\end{equation}
\end{Lemma}

\begin{proof}
Let $u\in\g_0$, $x\in\g$, and $z\in Z$.
Since $z$ is central and $u\in N$, we have
$u\cdot z=\Ll_z u=0$. By the
skew-symmetry of $\Ll_u$,
\[
\langle u\cdot x,z\rangle
=-\langle x,u\cdot z\rangle=0.
\]
Thus $u\cdot x\in Z^\perp=V$.
Moreover, since $\g_0$ is a left ideal,
$x\cdot u\in\g_0\subseteq V$.
Consequently, $[u,x]\in V$ for all
$u\in\g_0$ and $x\in\g$.
In particular, $\g_0$ is a Lie
subalgebra of $V$.

Now let $c\in C\cap\g_0$.
Since $c$ is central in the quotient
Lie algebra $V\simeq\g/Z$, we have
$[c,v]\in Z$ for every $v\in V$.
On the other hand, the preceding
argument gives $[c,v]\in V$.
As $Z$ is non-degenerate,
$Z\cap V=\{0\}$, and hence
$[c,V]=0$.

Furthermore, $[c,Z]=0$ because
$Z=Z(\g)$. Since $\g=Z\oplus V$,
it follows that $[c,\g]=0$, so
$c\in Z$. But $c\in V=Z^\perp$,
which implies $c=0$. Therefore
$
C\cap\g_0=\{0\}.
$

Since $V$ is a nonzero nilpotent
Lie algebra, its center is nonzero,
and hence $d\geq1$. Moreover,
$C\cap\g_0=\{0\}$ and
$\operatorname{codim}_V\g_0=r$
imply $d\leq r$.

Suppose that $d=r$. Then
$V=\g_0\oplus C$ as a direct sum
of vector spaces. Since $\g_0$
is a Lie subalgebra and $C$ is
central in $V$, this is a direct
product of Lie algebras.

As $\g_0$ contains
$ H\neq\{0\}$, it is
nonzero. Moreover, $\g_0$ is
nilpotent, being a Lie subalgebra
of the nilpotent Lie algebra $V$.
Thus its center $Z(\g_0)$ is
nonzero. Since $C$ is central in
$V$ and $V=\g_0\oplus C$,
every element of $Z(\g_0)$ is
also central in $V$. Hence
$
\{0\}\neq Z(\g_0)
\subseteq C\cap\g_0,
$
contradicting $C\cap\g_0=\{0\}$. Therefore $d<r$, completing
the proof.
\end{proof}

Since $H$ is totally isotropic and the metric has signature $(3,n-3)$, we have $r\leq 3$.
On the other hand, Lemma~\ref{lem:center-dimension}
gives $1\leq d<r$. Consequently, $r\in\{2,3\}$.

 We now prove that
\begin{equation}\label{eq:key-target}
\Ll_s(\g)\subseteq V=Z^\perp\quad \text{ for all }s\in\g^3.
\end{equation}

We use a common block calculation.
Let $F$ be a totally isotropic
$\Ll$-invariant subspace of dimension
$m$, and suppose that
$\Ll_x(F^\perp)\subseteq F$
for every $x\in\g$.

Choose a Witt decomposition
$\g=F\oplus E\oplus T$, where
$F$ and $T$ are totally isotropic
and in duality, while $E$ is
non-degenerate and orthogonal to
$F\oplus T$.
Let $G_E$ be the Gram matrix of
the restriction of the metric to $E$. With respect to dual bases of
$F$ and $T$, the skew-symmetry
of $\Ll_x$ gives
\begin{equation}\label{eq:block}
\Ll_x=
\begin{pmatrix}
-A_x^{\mathsf T}
&-B_x^{\mathsf T}G_E&C_x\\
0&0&B_x\\
0&0&A_x
\end{pmatrix},
\qquad C_x^{\mathsf T}=-C_x.
\end{equation}
Here $A_x\in\operatorname{End}(T)$,
$B_x:T\to E$, and $C_x:T\to F$. Taking commutators and using
$\Ll_{[x,y]}=[\Ll_x,\Ll_y]$
yields
\begin{equation}\label{eq:block-bracket}
A_{[x,y]}=[A_x,A_y],
\qquad
B_{[x,y]}=B_xA_y-B_yA_x.
\end{equation}

\ssbegin{Lemma}\label{lem:three}
Suppose that the center $Z$ is non-degenerate
and $\dim H=3$. Then \eqref{eq:key-target} holds.
\end{Lemma}

\begin{proof}
Since $H\subseteq V$ is totally isotropic of dimension
three, it is a maximal totally isotropic subspace of $\g$.
Consequently, $Q=\g_0/H$ is Euclidean.
Since both $\g_0$ and $H$ are invariant under $\Ll_x$,
each $\Ll_x$ induces on $Q$ a skew-symmetric nilpotent
operator. Such an operator on a Euclidean  vector space
must vanish. Thus
\begin{equation}\label{eq:Qvanishes}
\Ll_x(\g_0)\subseteq H
\quad \text{ for all } x\in\g.
\end{equation}
Since $N=\g_0+Z$ and $\Ll_x(Z)\subseteq H$,
it follows that $\Ll_x(N)\subseteq H$.
We may therefore use \eqref{eq:block} with
$F=H$, $F^\perp=N$, $m=3$, and $E$ Euclidean.
In particular, $T=\g/N$ has dimension three, and the metric
provides a natural identification of $H$ with $T^*$.

For $z\in Z$, the map $\Ll_z$ annihilates $N$ and has
image in $H$, so its only potentially nonzero block
is the skew-symmetric matrix $S_z=C_z:T\to T^*$.
Since the metric is flat and $z$ is central, we have
$[\Ll_x,\Ll_z]=\Ll_{[x,z]}=0$, for all $x\in \g$.
Taking the upper right block of this equality yields
\begin{equation}\label{eq:commute-S}
A_x^{\mathsf T}S_z+S_zA_x=0.
\end{equation}
Equivalently, viewing $S_z$ as an alternating bilinear
form on $T$, we have
\[
S_z(A_xu,v)+S_z(u,A_xv)=0
\quad \text{ for all } u,v\in T.
\]

Fix a nonzero volume form $\omega\in\Lambda^3T^*$. For any $z\in Z$, there exists a unique
$k_z\in T$ such that
$S_z(u,v)=\omega(k_z,u,v)$ for all $u,v\in T$.
It follows from \eqref{eq:commute-S} that
\[
\omega(k_z,A_xu,v)+\omega(k_z,u,A_xv)=0.
\]
On the other hand, for any $A\in\operatorname{End}(T)$,
we have
\[
\omega(Ak,u,v)+\omega(k,Au,v)+\omega(k,u,Av)
=\operatorname{tr}(A)\,\omega(k,u,v).
\]
Applying this identity to $A=A_x$ and $k=k_z$, we obtain
\[
\omega\big(A_xk_z-\operatorname{tr}(A_x)k_z,u,v\big)=0
\quad\text{ for all }u,v\in T.
\]
Since $\omega$ is non-degenerate,
$A_xk_z=\operatorname{tr}(A_x)k_z$.
Since $A_x$ is nilpotent, $\operatorname{tr}(A_x)=0$,
and hence $A_xk_z=0$ for all $x\in\g$ and $z\in Z$.

Put $K=\operatorname{span}\{k_z:z\in Z\}$.
We claim that $\dim K\geq2$.
Indeed, suppose that $\dim K\leq1$.
If $K=\{0\}$, then $k_z=0$ for every $z\in Z$,
and hence $S_z=0$, contradicting
$\sum_{z\in Z}\im S_z=H$.
Thus, there exists a nonzero vector $k\in T$ such that
$K=\mathbb Rk$. For every $z\in Z$, there exists
$\lambda_z\in\mathbb R$ such that $k_z=\lambda_z k$.
By the trilinearity of $\omega$, we have
\[
S_z(u,v)=\omega(k_z,u,v)
=\lambda_z\omega(k,u,v)
\quad\text{ for all }u,v\in T.
\]
Hence $S_z=\lambda_z S$, where
$S=\omega(k,\cdot,\cdot)$ is a nonzero alternating
bilinear form on $T$. Since $\dim T=3$, the rank of
$S$ is two. Consequently, $
\sum_{z\in Z}\im S_z\subseteq\im S,
$ which implies that
\[
\dim H
=\dim\left(\sum_{z\in Z}\im S_z\right)
\leq\dim\im S=2,
\]
contradicting the assumption that $\dim H=3$.
Therefore, $\dim K\geq2$.

By construction, $K\subseteq\ker A_x$ for every
$x\in\g$. If $\dim K=3$, then $K=T$, and hence $A_x=0$.
If $\dim K=2$, then $A_x$ induces a nilpotent
endomorphism on the one-dimensional quotient $T/K$.
This induced endomorphism must vanish, so that
$A_x(T)\subseteq K$. Consequently, in both cases,
$\im A_y\subseteq K\subseteq\ker A_x$ for all
$x,y\in\g$, and therefore
\begin{equation}\label{eq:AA-zero}
A_xA_y=0\quad \text{ for all } x,y\in\g.
\end{equation}

It follows from \eqref{eq:block-bracket} that  $A_{[x,y]}=0$,
and hence $A_s=0$ for every $s\in\g^2$.
Moreover, for all $x,y,t\in\g$, we have
\begin{align*}
B_{[x,[y,t]]}
=B_xA_{[y,t]}-B_{[y,t]}A_x=-(B_yA_t-B_tA_y)A_x=-B_yA_tA_x+B_tA_yA_x=0,
\end{align*}
where the last equality follows from
\eqref{eq:AA-zero}.
Since $\g^3=[\g,\g^2]$ is spanned by the elements
$[x,[y,t]]$, with $x,y,t\in\g$, we conclude that
$A_s=B_s=0$ for every $s\in\g^3$. Hence $\Ll_s(\g)\subseteq H\subseteq V$,
as required.
\end{proof}

\ssbegin{Lemma}\label{lem:lorentz}
Let $Q$ be a Lorentzian vector space and $\rho:\mathfrak a\to\mathfrak{so}(Q)$ a nonzero representation of a nilpotent Lie algebra such that every $\rho(x)$ is nilpotent. Then there is a nonzero isotropic $v\in Q$ with $\rho(x)v=0$ for all $x\in\mathfrak a$.
\end{Lemma}

\begin{proof}
We argue by induction on $\dim Q$. Since each $\rho(x)$ is nilpotent and the image $\rho(\mathfrak a)$ is a Lie algebra of nilpotent endomorphisms, Engel's theorem yields a nonzero vector $v\in Q$ such that $\rho(x)v=0$ for every $x\in\mathfrak a$. If $\langle v,v\rangle=0$, this is the required vector.

Suppose that $\langle v,v\rangle\neq0$. Then $Q=\R v\oplus v^\perp$ orthogonally. The orthogonal complement is invariant under every $\rho(x)$: indeed, for $u\in v^\perp$,
\[
\langle\rho(x)u,v\rangle=-\langle u,\rho(x)v\rangle=0.
\]
Moreover, each restricted operator $\rho(x)|_{v^\perp}$ remains skew-symmetric and nilpotent.

If $v$ is timelike, $v^\perp$ is Euclidean.  A skew-symmetric nilpotent operator on a Euclidean space vanishes, so $\rho(x)|_{v^\perp}=0$ for all $x$. Together with $\rho(x)v=0$, this forces $\rho=0$, contrary to the hypothesis.

Thus $v$ is spacelike, and $v^\perp$ is Lorentzian of dimension $\dim Q-1$. The restricted representation on $v^\perp$ cannot be zero, since $\rho(x)$ already vanishes on $\R v$ and $Q=\R v\oplus v^\perp$. It therefore satisfies the same hypotheses in a strictly smaller Lorentzian space. By the induction hypothesis there is a nonzero isotropic $w\in v^\perp$ annihilated by every restricted operator; hence $\rho(x)w=0$ for every $x\in\mathfrak a$.

The induction is well-founded: in Lorentzian dimensions one and two, every skew-symmetric nilpotent operator is zero, so a nonzero representation as in the statement can occur only in dimension at least three.
\end{proof}

\ssbegin{Lemma}\label{lem:two}
Assume that $Z$ is non-degenerate and $\dim H=2$. Then \eqref{eq:key-target} holds.
\end{Lemma}

\begin{proof}
The $\Ll$-invariant subspace $N$ has codimension
two in $\g$. Each $\Ll_x$ induces a nilpotent
endomorphism $\overline{\Ll}_x$ on $T_0=\g/N$.
Since these operators form a representation
of the nilpotent Lie algebra $\g$, Engel's
theorem provides a basis of $T_0$ in which
all $\overline{\Ll}_x$ are strictly upper
triangular. In dimension two this implies
\begin{equation}\label{eq:two-by-two}
\overline L_x\,\overline L_y=0
\quad\text{on }T_0\quad \text{ for all } x, y\in\g.
\end{equation}
Since $Z$ is non-degenerate, the orthogonal
complement $V=Z^\perp$ is non-degenerate.
Moreover, by the definitions of $N$ and
$H$, we have $N=H^\perp$.
As $H\subseteq V$, it follows that
$
\g_0=N\cap V=H^{\perp_V}.$ Since $H$ is totally isotropic,
$H\subseteq\g_0$. Furthermore,
the radical of the restriction of the metric
to $\g_0$ is
\[
\begin{aligned}
\operatorname{Rad}(\g_0)
=\g_0\cap\g_0^{\perp_V}=H^{\perp_V}\cap(H^{\perp_V})^{\perp_V}=H^{\perp_V}\cap H=H.
\end{aligned}
\]
Here we used the non-degeneracy of the metric
on $V$, which implies
$(H^{\perp_V})^{\perp_V}=H$.

Therefore the restriction of the metric
to $\g_0$ descends to a well-defined
non-degenerate metric on $
Q=\g_0/H.$ Since both $\g_0$ and $H$ are
$\Ll$-invariant, each $\Ll_x$ induces a
nilpotent skew-symmetric endomorphism
of $Q$.

\emph{First suppose that $\Ll_x$ induces
zero on $Q$ for all $x\in\g$.} This means that
$\Ll_x\g_0\subseteq H$ for every
$x\in\g$. Since
$N=Z\oplus\g_0$ and
$\Ll_xZ\subseteq H$, we obtain $
\Ll_xN\subseteq H$ for all $x\in\g.$

Taking $F=H$ and $F^\perp=N$,
we obtain \eqref{eq:block} with $m=2$.
The induced operators $A_x$ on
$T=\g/N=T_0$ satisfy
$A_xA_y=0$ by \eqref{eq:two-by-two}.
Thus $A_s=B_s=0$ for all $s\in\g^3$ by \eqref{eq:block-bracket}. The remaining block of $L_s$ takes values in $F=H \subseteq V$, proving \eqref{eq:key-target} in this case.

\emph{Now suppose that the induced representation on $Q$ is nonzero.} Since $H$ is a two-dimensional
totally isotropic subspace of
the non-degenerate space $V$,
the index of
$Q=H^{\perp_V}/H$ is at most one. If $Q$ were definite, every
nilpotent skew-symmetric
endomorphism of $Q$ would vanish,
contradicting the assumption that
the induced representation is nonzero.
Therefore $Q$ is indefinite.
Since its index is at most one,
$Q$ is Lorentzian. Moreover, the index of $V$ is
the sum of $\dim H=2$ and the
index of $Q$, and hence equals
three. Since $\g=Z\oplus V$
orthogonally and the index of
$\g$ is three, $Z$ is
positive definite. By Lemma~\ref{lem:lorentz}, there exists
a nonzero isotropic vector $\bar v\in Q$
annihilated by all the induced operators
$\Ll_x$. Choose $v\in\g_0$ representing $\bar v$,
and put $F=H\oplus\R v$.
Since $\bar v$ is isotropic,
$\langle v,v\rangle=0$. Moreover,
$v\in\g_0=H^{\perp_V}$, so $v$ is
orthogonal to $H$. It follows that
$F$ is a totally isotropic subspace
of dimension three. Furthermore, the equality
$\overline{\Ll}_x\bar v=0$ in $Q$
means that $\Ll_xv\in H$.
Since $H$ is $\Ll$-invariant,
we conclude that $F$ is $\Ll$-invariant. As  $\Ll_x$ is skew-symmetric,
$F^\perp$ is also $\Ll$-invariant. Since the metric has index
three and $F$ is totally isotropic
of dimension three, the quotient
$F^\perp/F$ is positive definite.
The operators induced by $\Ll_x$
on this quotient are nilpotent and
skew-symmetric, and hence vanish.
Consequently,
\begin{equation}\label{eq:lagrangian-flag}
\Ll_x(F^\perp)\subseteq F
\quad \text{ for all } x\in\g.
\end{equation}
We now use \eqref{eq:block} with
$m=3$. The complementary space
$E$ may be chosen positive definite
and containing $Z$. Indeed,
$Z\subseteq F^\perp$ because
$F\subseteq V=Z^\perp$, and
$Z$ is positive definite and
orthogonal to $F$. Thus its image
in the definite quotient
$F^\perp/F$ is non-degenerate and
can be included in the choice of $E$. Set $T=\g/F^\perp$ and $\ell=N/F^\perp\subseteq T$. Because $F\supseteq H$, we have $F^\perp\subseteq N$, and $\dim\ell=1$. The line $\ell$ is invariant under each $A_x$ and, since $A_x$ is nilpotent, $A_x\ell=0$. Moreover, $T/\ell\simeq\g/N=T_0$, so \eqref{eq:two-by-two} gives
\begin{equation}\label{eq:flag-products}
A_xA_y(T)\subseteq\ell,\qquad
A_x\ell=0,\qquad
A_xA_yA_w=0\quad \text{ for all }x,y,w\in\g.
\end{equation}

Let $\pr_Z:E\to Z$ denote the
orthogonal projection. We claim that
\begin{equation}\label{eq:B-ell}
\pr_Z(B_x\ell)=0
\quad \text{ for all } x\in\g.
\end{equation}
Indeed, since $N=Z\oplus\g_0$
and $Z\subseteq F^\perp$, every
class in $\ell=N/F^\perp$ admits
a representative $u\in\g_0$. Moreover, the $E$-component of
$\Ll_xu$ depends only on the class
of $u$ modulo $F^\perp$, because
$\Ll_x(F^\perp)\subseteq F$ by
\eqref{eq:lagrangian-flag}.
Thus $B_x$ is well-defined on $\ell$. Since $\g_0$ is $\Ll$-invariant,
$\Ll_xu\in\g_0\subseteq V=Z^\perp$.
As $F\subseteq V$ and $Z\subseteq E$,
the $E$-component $B_x\bar u$ is
orthogonal to $Z$. Hence
$\pr_Z(B_x\bar u)=0$, which proves
\eqref{eq:B-ell}. 

Now let $s=[w,[x,y]]$. From \eqref{eq:block-bracket} and \eqref{eq:flag-products},
\[
A_s=[A_w,[A_x,A_y]]=0,
\qquad
B_s=B_w(A_xA_y-A_yA_x)
-(B_xA_y-B_yA_x)A_w.
\]
Every term of $B_s(T)$ lies in $B_w\ell+B_x\ell+B_y\ell$, so \eqref{eq:B-ell} yields $\pr_{Z}B_s=0$. In \eqref{eq:block}, the $F$-blocks are already contained in $V=Z^\perp$, whereas the $E$-block of $\Ll_s$ is $B_s$. Consequently $\Ll_s(\g)\subseteq V$ for every $s\in\g^3$.
\end{proof}

\ssbegin{Lemma}\label{lem:class-two}
Assume that $Z$ is non-degenerate, $r\in\{2,3\}$, and \eqref{eq:key-target} holds. Then $V=Z^\perp$, endowed with the bracket induced from $\g/Z$, is nilpotent of class at most two.
\end{Lemma}
\begin{proof}
Assume that the nilpotent Lie algebra $V$ has class $k\geq3$. Choose a nonzero $c\in V^k\subseteq Z(V)$. Since $V\simeq\g/Z$, there exist $s\in\g^k\subseteq\g^3$ and $z\in Z$ with $s=c+z$. By \eqref{eq:key-target}, $\Ll_s(\g)\subseteq V$. Also $L_z(\g)\subseteq H\subseteq V$. Therefore $\Ll_c(\g)\subseteq V$.

For $x\in\g$ and $t\in Z$, Koszul's formula and the centrality of $t$ give
\begin{equation}\label{eq:koszul-central}
2\langle \Ll_cx, t\rangle=\langle [c,x], t\rangle.
\end{equation}
The left-hand side vanishes, while $[c,x]\in Z$ because $c\in Z(V)$. As the metric on $Z$ is non-degenerate, $[c,x]=0$ for all $x$. Hence $c\in Z\cap V=0$, a contradiction.
\end{proof}

\ssbegin{Lemma}\label{lem:class-two-exclude}
Assume that $Z$ is non-degenerate, $r=\dim H\in\{2,3\}$, and $V$ is nilpotent of class at most two. Then a contradiction follows.
\end{Lemma}
\begin{proof}
Let $C=Z(V)$ and $d=\dim C$. By Lemma~\ref{lem:center-dimension}, $1\leq d<r$. If $V$ is abelian, then $C=V$ and $C\cap \g_0= \g_0\neq0$, already a contradiction. Thus assume $V$ is two-step nilpotent. Since $ \g_0$ is a Lie subalgebra of $V$, we have
\[
[ \g_0, \g_0]_V\subseteq \g_0\cap[V,V]_V
\subseteq \g_0\cap C=0.
\]
Consequently, the map
\[
\Phi:\g_0\longrightarrow\operatorname{Hom}\bigl(V/(\g_0+C),\,C\bigr),\qquad
\Phi(u)(v+\g_0+C)=[u,v]_V,
\]
is well-defined. Indeed, since $V$ is two-step nilpotent, we have
$[V,V]_V\subseteq C$. Moreover, $[\g_0,\g_0]_V=0$ and $[\g_0,C]_V=0$.
Consequently, replacing $v$ by $v+u'+c$, with $u'\in\g_0$ and $c\in C$, does
not change $[u,v]_V$ for any $u\in\g_0$.

If $\Phi(u)=0$, then $[u,V]_V=0$, so $u\in C$. Since $u\in\g_0$ and
$C\cap\g_0=\{0\}$, we obtain $u=0$. Hence $\Phi$ is injective. Since $H \subseteq \mathfrak{g}_0$,  $\operatorname{codim}_V \g_0=r$ and $ \g_0\cap C=0$, it follows that
\begin{equation}\label{eq:dimension-contradiction}
r\leq\dim \g_0\leq d(r-d).
\end{equation}
For $r=2$, necessarily $d=1$, giving $2\leq\dim \g_0\leq1$. For $r=3$, $d\in\{1,2\}$, giving $3\leq\dim \g_0\leq2$. Both are impossible.
\end{proof}

\noindent\textit{Completion of the proof of Theorem~\ref{frist-main}.} Suppose that $Z$ is non-degenerate. If $r\leq1$, then
$\operatorname{Im}\Ll_z\subseteq H$
implies
$\operatorname{rank}\Ll_z\leq1$
for every $z\in Z$.
Since $\Ll_z$ is skew-symmetric,
Lemma~\ref{skew-sy} gives
$\Ll_z=0$ for every $z\in Z$.

By the Koszul formula,
$[\g,\g]\subseteq Z^\perp$.
On the other hand, since $\g$
is non-abelian and nilpotent,
we have
$
Z\cap[\g,\g]\neq\{0\}.
$
Thus
$Z\cap Z^\perp\neq\{0\}$,
contradicting the
non-degeneracy of $Z$.

Suppose $r=2$. Lemma~\ref{lem:two} establishes \eqref{eq:key-target}. Lemma~\ref{lem:class-two} then shows that $V$ has class at most two, contradicting Lemma~\ref{lem:class-two-exclude}.

Finally, suppose $r=3$. Lemma~\ref{lem:three} establishes \eqref{eq:key-target}, and the same two lemmas yield a contradiction.

Thus every possible value of $r$ leads
to a contradiction. Therefore the center
$Z$ is necessarily degenerate, as claimed.
\qed

\section{Existence of totally isotropic two-sided ideals}\label{S3}

In this section, we establish a
structural result for 
flat nilpotent non-abelian pseudo-Riemannian Lie algebras of signature
$(3,n-3)$. More precisely, we
prove the existence of a nonzero
totally isotropic two-sided ideal
of the Levi-Civita algebra whose
orthogonal complement is also
a two-sided ideal. This result
will be essential for the
double extension construction
developed in Section~\ref{S4}.

For flat Lorentzian nilpotent Lie algebras,
the results of Aubert and Medina \cite{AM}
imply that every element $z\in Z\cap Z^\perp$
satisfies $\Ll_z=\Rr_z=0$.
Boucetta and Lebzioui \cite[Theorem~4.1]{BL}
established the same property for flat
nilpotent pseudo-Riemannian Lie algebras
of signature $(2,n-2)$.

However, this property does not extend to
signature $(3,n-3)$. Indeed, the following
six-dimensional example exhibits a nonzero
element $z\in Z\cap Z^\perp$ for which
$\Ll_z=\Rr_z\neq 0$.



\ssbegin{Example}\label{ex:degenerate-center}
Let $\g$ be the Lie algebra with basis
$\mathcal B=(p,e_1,e_2,e_3,e_4,d)$ and
nonzero Lie brackets
\[
[d,e_3]=2e_1,\qquad
[d,e_4]=-e_2+2e_3,\qquad
[e_3,e_4]=p.
\]
Equip $\g$ with the non-degenerate
symmetric bilinear form determined by
\[
\langle p,d\rangle
=\langle e_1,e_4\rangle
=\langle e_2,e_3\rangle=1,
\]
all other pairings between basis vectors
being zero.

Then $(\g,\langle\cdot,\cdot\rangle)$
is a three-step nilpotent flat
pseudo-Riemannian Lie algebra of
signature $(3,3)$. Moreover,
\[
e_2\in Z\cap Z^\perp,
\qquad
\Ll_{e_2}=\Rr_{e_2}\neq0.
\]
\end{Example}

\begin{proof}
It is easy to see that $\g$ is three-step
nilpotent. Moreover, the metric is the
orthogonal direct sum of three hyperbolic
planes and therefore has signature $(3,3)$.

By Koszul's formula, the nonzero
Levi-Civita products are
\[
\begin{aligned}
d\cdot e_2&=-e_1,
&d\cdot e_3&=e_1,
&d\cdot e_4&=-e_2+e_3, &
e_2\cdot d&=-e_1,\\
e_2\cdot e_4&=p, &
e_3\cdot d&=-e_1,
&e_3\cdot e_4&=p,&
e_4\cdot d&=-e_3,
&e_4\cdot e_2&=p.
\end{aligned}
\]

A direct computation shows that the metric is flat.

Furthermore, the center is
\[
Z=\operatorname{span}\{p,e_1,e_2\}.
\]
The restriction of the metric to
$Z$ is identically zero. Thus
$e_2\in Z\cap Z^\perp$. Nevertheless, the Levi-Civita
product satisfies
\[
\Ll_{e_2}d=-e_1\neq0,
\qquad
\Ll_{e_2}e_4=p\neq0.
\]
Therefore $\Ll_{e_2}\neq0$.
Since $e_2$ is central,
$\Rr_{e_2}=\Ll_{e_2}$, completing
the proof.
\end{proof}

The preceding example shows that, in signature
$(3,n-3)$, the condition
$\Ll_z=\Rr_z=0$ need not hold for every
$z\in Z\cap Z^\perp$. Nevertheless, this
does not rule out the existence of a nonzero
element in $Z\cap Z^\perp$ satisfying this
condition. We now turn to the existence
of such an element.
\ssbegin{Theorem}\label{thm-main}
Let $G$ be a  nilpotent non-abelian
Lie group equipped with a flat
left-invariant pseudo-Riemannian metric
of signature $(3,n-3)$, where $n\geq6$.
 Then there exists a nonzero element
$e\in Z\cap Z^\perp$ such that
\begin{equation}\label{mainclaim}
\Ll_e=\Rr_e=0.
\end{equation}
Consequently, $I=\R e$ is a one-dimensional totally isotropic two-sided
ideal of the Levi-Civita algebra, and $I^\perp=e^\perp$ is also a
two-sided ideal.
\end{Theorem}

The proof of Theorem~\ref{thm-main} relies on the following sequence of lemmas. This will depend on the dimension of $H$.

\ssbegin{Lemma}\label{r1}
If $\dim H\leq 1$, then $\Ll_s=\Rr_s=0$
for all $s\in S$.
\end{Lemma}

\begin{proof}
For each $z\in Z$, the image of $\Ll_z$ is contained in $H$.
Thus $\operatorname{rank} \Ll_z\le\dim H\le1$. Lemma~\ref{skew-sy}
forces $\Ll_z=0$ for every $z\in Z$.
Choose any $0\ne s\in S$; it must exist due to the degeneracy of the center.
Then $\Ll_s=0$, and hence $\Rr_s=\Ll_s=0$.
\end{proof}

\ssbegin{Lemma}\label{lem-ranktwo}
Let $z\in Z$ be such that $\operatorname{rank}\Ll_z=2$.
Then $z\notin\operatorname{Im}\Ll_z$.
\end{Lemma}

\begin{proof}
Suppose that $z\in\operatorname{Im}\Ll_z$. Since
$\Ll_z$ is skew-symmetric, we have
$\ker\Ll_z=(\operatorname{Im}\Ll_z)^\perp
\subseteq z^\perp$. Moreover,
$\operatorname{rank}\Ll_z=2$ implies
$\dim(z^\perp/\ker\Ll_z)=1$. 

Consider the skew-symmetric bilinear form
$\omega_z(x,y)=\langle\Ll_zx,y\rangle$.
Since $\omega_z$ vanishes whenever one of its
arguments belongs to $\ker\Ll_z$, its restriction
to $z^\perp$ induces a skew-symmetric form on
$z^\perp/\ker\Ll_z$. As this quotient is
one-dimensional, the induced form vanishes.
Consequently,
$\langle\Ll_zx,y\rangle=0$ for all
$x,y\in z^\perp$.

By the Koszul formula \eqref{lv}, $
\langle[x,y],z\rangle
=-2\langle\Ll_zx,y\rangle=0,$ for all $x,y\in z^\perp$.
Consequently, $z^\perp$ is a Lie
subalgebra of codimension one.
Since $\g$ is nilpotent,
Lemma~\ref{lem-codim} gives
$
[\g,\g]\subseteq z^\perp.
$
It follows that
$\langle[x,y],z\rangle=0$
for all $x,y\in\g$, and therefore
$\langle\Ll_zx,y\rangle=0$
for all $x,y\in\g$.
By non-degeneracy of the metric,
$\Ll_z=0$, contradicting
$\operatorname{rank}\Ll_z=2$.
\end{proof}

\ssbegin{Lemma}\label{dimH3}
Suppose that $\dim H=3$. Then
$\Ll_e=\Rr_e=0$ for every $e\in S$.
\end{Lemma}

\begin{proof}
Since $S+H$ is totally isotropic and the metric has
index three, we have $\mathrm{dim} (S+H) \leq 3$. Since $\dim (H)=3$ and $H\subset S+H$ then $H=H+S$; thus, $S\subseteq H$. Let 
$
0\neq e\in S, $ and put $T:=\g/N$. The non-degeneracy of the metric
induces a canonical isomorphism
$\iota:H\longrightarrow T^*$ defined by
$\iota(h)(\bar{x})=\langle h,x\rangle$.
In particular, $\dim T=3$.

For each $z\in Z$, consider the skew-symmetric bilinear
form $\omega_z$ on $T$ given by
$
\omega_z(\bar{x},\bar{y})=\langle\Ll_zx,y\rangle.$
This is well defined since $N\subseteq\ker\Ll_z$
and $\Ll_z$ is skew-symmetric. Set
$W=\{\omega_z:z\in Z\}\subseteq\Lambda^2T^*$.
Since $H=\sum_{z\in Z}\operatorname{Im}\Ll_z$,
we necessarily have $\dim W\geq2$. Indeed, if $\dim W\leq1$, then, since
$H=\sum_{z\in Z}\operatorname{Im}\Ll_z$
is nonzero, there exists $z_0\in Z$ such that
$\omega_{z_0}\neq0$, and every $\omega_z$
is a scalar multiple of $\omega_{z_0}$.
Thus, for each $z\in Z$, there exists
$\lambda_z\in\mathbb R$ such that
\[
\langle\Ll_zx,y\rangle
=\lambda_z\langle\Ll_{z_0}x,y\rangle
\]
for all $x,y\in\g$. By non-degeneracy,
$\Ll_z=\lambda_z\Ll_{z_0}$.
Consequently,
$H=\operatorname{Im}\Ll_{z_0}$.
However, $\Ll_{z_0}$ is nonzero and
skew-symmetric, and its image is contained
in the three-dimensional space $H$.
Its rank must therefore be two, by
Lemma~\ref{skew-sy}, contradicting
$\dim H=3$.

Consider the linear map
$
W\longrightarrow\Lambda^3T^*
$, $\omega\longmapsto\iota(e)\wedge\omega.$ Since $\dim W\geq2$ and $\dim\Lambda^3T^*=1$,
there exists $z\in Z$ such that
$\omega_z\neq0$ and
$\iota(e)\wedge\omega_z=0$.

As $\dim T=3$, every nonzero alternating
two-form on $T$ is decomposable. Thus, we may
write $\omega_z=\alpha\wedge\beta$, where
$\alpha,\beta\in T^*$ are linearly independent.
The equality $\iota(e)\wedge\alpha\wedge\beta=0$
implies
$\iota(e)\in\operatorname{span}\{\alpha,\beta\}$. We now show that
$\operatorname{Im}(\iota\circ\Ll_z)
=\operatorname{span}\{\alpha,\beta\}$.
Indeed, for all $x,y\in\g$, we have
\[
\begin{aligned}
\iota(\Ll_zx)(\bar y)
=\langle\Ll_zx,y\rangle
=\omega_z(\bar x,\bar y)
=\alpha(\bar x)\beta(\bar y)
  -\beta(\bar x)\alpha(\bar y).
\end{aligned}
\]
Consequently, as elements of $T^*$,
\[
\iota(\Ll_zx)
=\alpha(\bar x)\beta-\beta(\bar x)\alpha.
\]
It follows immediately that
\[
\operatorname{Im}(\iota\circ\Ll_z)
\subseteq\operatorname{span}
\{\alpha,\beta\}.
\]

Since $\alpha$ and $\beta$ are linearly independent,
the linear map
$
T\longrightarrow\mathbb R^2,\;
v\longmapsto(\alpha(v),\beta(v))
$
has rank two and is therefore surjective.
Hence there exist $v_1,v_2\in T$ such that
\[
\alpha(v_1)=1,\quad \beta(v_1)=0,
\qquad
\alpha(v_2)=0,\quad \beta(v_2)=1.
\]
Choose $x_1,x_2\in\g$ whose classes
in $T$ are $v_1,v_2$, respectively.
The preceding identity yields
\[
\iota(\Ll_zx_1)=\beta,
\qquad
\iota(\Ll_zx_2)=-\alpha.
\]
Thus both $\alpha$ and $\beta$ belong
to $\operatorname{Im}(\iota\circ\Ll_z)$,
which proves the reverse inclusion.
Consequently,
\[
\operatorname{Im}(\iota\circ\Ll_z)
=\operatorname{span}\{\alpha,\beta\}.
\]  As $\iota(e)$ belongs to this image, there
exists $a\in\g$ such that
$\iota(e)=\iota(\Ll_za)$.
The injectivity of $\iota$ now gives
$
e=\Ll_za,$
and therefore $e\in\operatorname{Im}\Ll_z$.

Choose $a\in\g$ such that $e=z\cdot a$.
By the centrality of $z$, and identity  \eqref{eq:flat-identities}, we have
$\Rr_e=\Rr_{z\cdot a}=\Ll_z\circ \Rr_a$ . Since $e$ is central, $\Ll_e=\Rr_e$, and hence
$
\operatorname{Im}\Ll_e
\subseteq\operatorname{Im}\Ll_z.
$
Suppose that $\Ll_e\neq0$.  Since $\Ll_e$ is skew-symmetric
and $\operatorname{Im}\Ll_e\subseteq H$,
with $\dim H=3$, its rank is two by Lemma \ref{skew-sy}.
Similarly, $\omega_z\neq0$ implies
that $\Ll_z$ is nonzero, and hence
$\operatorname{rank}\Ll_z=2$. Since
$\operatorname{Im}\Ll_e
\subseteq\operatorname{Im}\Ll_z$,
and both images have dimension two,
we conclude that $
\operatorname{Im}\Ll_e
=\operatorname{Im}\Ll_z$. As $e\in\operatorname{Im}\Ll_z$,
we obtain $e\in\operatorname{Im}\Ll_e$,
contradicting Lemma~\ref{lem-ranktwo}.
Therefore $\Ll_e=0$, and the
centrality of $e$ gives $\Rr_e=0$.
\end{proof}

\ssbegin{Lemma}\label{lem-dimH2}
Suppose that $\dim H=2$ and $S\cap H\neq\{0\}$.
Then $\Ll_e=\Rr_e=0$ for every $e\in S\cap H$.
\end{Lemma}

\begin{proof}
Let $e\in S\cap H$. If $\Ll_e=0$, then
$\Rr_e=0$ by the centrality of $e$.
Suppose otherwise that $\Ll_e\neq0$.
Since $\Ll_e$ is skew-symmetric and
$\operatorname{Im}\Ll_e\subseteq H$,
Lemma~\ref{skew-sy} implies that
$\operatorname{rank}\Ll_e=2$.
Consequently,
$\operatorname{Im}\Ll_e=H$, and hence
$e\in\operatorname{Im}\Ll_e$, contrary
to Lemma~\ref{lem-ranktwo}.
Therefore $\Ll_e=0$, and the centrality
of $e$ also gives $\Rr_e=0$.
\end{proof}



We now turn to the remaining case
\begin{equation}\label{eq:exceptional}
\dim H=2,\qquad S\cap H=\{0\}.
\end{equation}
These assumptions will remain in force throughout
the following lemmas.

By Theorem~\ref{frist-main}, the center $Z$ is
degenerate, so $S=Z\cap Z^\perp$ is nonzero.
Since $S+H$ is totally isotropic and the metric
has signature $(3,n-3)$, we have
$\dim(S+H)\leq 3$. Moreover, $S\cap H=\{0\}$
and $\dim H=2$ imply
\[
1\leq\dim S=\dim(S+H)-2\leq 1.
\]
Thus $\dim S=1$, and we may write
$S=\R e$ for some nonzero $e\in S$.

If $\Ll_e=0$, then $\Rr_e=\Ll_e=0$,
since $e$ is central, and the desired
conclusion follows. We may therefore
assume, for the sake of contradiction,
that $\Ll_e\neq 0$.

By Lemma~\ref{lem-spaces},
$\operatorname{Im}\Ll_e\subseteq H$.
Since $\dim H=2$ and $\Ll_e$ is
skew-symmetric, Lemma~\ref{skew-sy}
implies that $\operatorname{rank}\Ll_e=2$.
Consequently,
$\operatorname{Im}\Ll_e=H$.
Furthermore, $N\subseteq\ker\Ll_e$,
and
\[
\dim N=n-\dim H=n-2
=\dim\ker\Ll_e.
\]
Hence
\begin{equation}\label{eq-special}
\operatorname{rank}\Ll_e=2,\qquad
\operatorname{Im}\Ll_e=H,\qquad
N=\ker\Ll_e.
\end{equation}

Set
\begin{equation}\label{eq:JF}
J:=\R e\oplus H,\qquad F:=J^\perp.
\end{equation}
By Lemma~\ref{lem-spaces}, $J=S+H$
is a totally isotropic left ideal of
dimension three. Since the Witt index
of the metric is three, $J$ is maximal
totally isotropic. In particular,
$J\subseteq F$ and $F^\perp=J$.

We now outline the strategy for treating
this remaining case. Arguing by contradiction,
we assume that $\Ll_e\neq 0$ and consider
the three-dimensional maximal totally
isotropic left ideal $J=\R e\oplus H$.
Our first step is to investigate the action of the Levi-Civita product on $H$ and establish that $H\cdot H=0$.
We then study the left multiplications
associated with elements of $H$ and prove that $J$ is in fact a two-sided ideal. Finally, we show that the existence of such an ideal forces $S\cap H\neq\{0\}$,
contradicting our standing assumption.
This will complete the proof that
$\Ll_e=\Rr_e=0$.

\ssbegin{Lemma}\label{lem-normal}
There exist a basis $(w,t)$ of $H$ and a linear form
$\lambda:\g\to\R$ such that, for every $x\in\g$,
\begin{equation}\label{eq:rhoform}
x\cdot w=0,\qquad x\cdot t=\lambda(x)w,
\qquad \lambda([\g,\g])=0.
\end{equation}
Moreover $H$ is an abelian Lie subalgebra and
\begin{equation}\label{eq:Hthree}
w\cdot w=w\cdot t=t\cdot w=0.
\end{equation}
\end{Lemma}

\begin{proof}
Since $H$ is a left ideal, the map
$
\rho:\g\longrightarrow\mathfrak{gl}(H)$,
 $\rho(x)=\Ll_x|_H,$ is well defined. Moreover, flatness implies
$
\rho([x,y])=[\rho(x),\rho(y)]
$
for all $x,y\in\g$, so $\rho$ is a
Lie algebra representation.

As established in  Section \ref{S2},
every $\Ll_x$ is nilpotent. Since
$H$ is $\Ll_x$-invariant, each
$\rho(x)$ is also nilpotent.
By Engel's theorem, there exists
a basis $(w,t)$ of the
two-dimensional space $H$
such that every $\rho(x)$ is
strictly upper triangular.
Consequently, there exists a
linear form $\lambda:\g\to\R$
satisfying
\[
x\cdot w=0,\qquad
x\cdot t=\lambda(x)w, \quad \text{ for all  } x\in\g.
\]

Since all strictly upper triangular
$2\times2$ matrices commute, we have
\[
\rho([\g,\g])=[\rho(\g),\rho(\g)]=0.
\]
It follows that
$\lambda([\g,\g])=0$.

Finally, $H$ is a Lie subalgebra
because it is a left ideal.
Since $\g$ is nilpotent, so is $H$.
Every two-dimensional nilpotent
Lie algebra is abelian, and hence
$[w,t]=0$.
Together with $x\cdot w=0$, this gives
\[
w\cdot w=w\cdot t=t\cdot w=0.
\qedhere\]
\end{proof}


\ssbegin{Lemma}\label{lem-Fproperties}
For every $h\in H$, we have
$\Rr_h(\g)\subseteq H$.
Moreover, $
\g\cdot F\subseteq J.$
In particular, $\Ll_h(F)\subseteq J$ for every
$h\in H$, and $F\cdot F\subseteq J$.
\end{Lemma}

\begin{proof}
Since $H$ is a left ideal, we have
$x\cdot h\in H$ for every
$x\in\g$ and $h\in H$. Hence
$\Rr_h(\g)\subseteq H$.

Recall that $J$ is a maximal
totally isotropic left ideal and
$F=J^\perp$. Since every $\Ll_x$
is skew-symmetric, both $J$ and
$F$ are invariant under $\Ll_x$.
Thus $\Ll_x$ induces an endomorphism
$\overline{\Ll}_x$ of $F/J$.

The induced metric on $F/J$ is
positive definite, and
$\overline{\Ll}_x$ is
skew-symmetric with respect to it.
Moreover, $\Ll_x$ is nilpotent,
so $\overline{\Ll}_x$ is nilpotent.

A nilpotent skew-symmetric
endomorphism of a positive-definite
inner product space is zero.
Therefore
$\overline{\Ll}_x=0$ for every
$x\in\g$, which means that
$
\Ll_x(F)\subseteq J
\qquad\text{for all }x\in\g.$ In particular,
$\Ll_h(F)\subseteq J$ for every
$h\in H$, and $F\cdot F\subseteq J$.
\end{proof}




Choose a positive-definite complement
$E$ of $J$ in $F$, so that
$F=J\oplus E$.

Since $F=N\cap e^\perp$ and
$e\notin N^\perp=H$, there exists
$f_0\in N$ satisfying
$\langle e,f_0\rangle=1$.
By subtracting a suitable element
of $E$, we may assume that $f_0$
is orthogonal to $E$.
Furthermore, replacing $f_0$ by
\[
f=f_0-\frac12\langle f_0,f_0\rangle e
\]
makes $f$ isotropic while preserving
$f\in N$, $\langle e,f\rangle=1$,
and $f\perp E$.

We may complete $f$ to a totally
isotropic subspace
$T=\operatorname{span}\{a,b,f\}$
orthogonal to $E$ and in duality
with $J$, so that
\[
\g=J\oplus E\oplus T,
\text{ with }
\langle w,a\rangle
=\langle t,b\rangle
=\langle e,f\rangle=1,
\]
all other pairings between the
corresponding basis vectors of
$J$ and $T$ being zero.

Since $F\subseteq N=\ker\Ll_e$
and $f\in N$, the operator $\Ll_e$
vanishes on $F\oplus\R f$.
Moreover, $\operatorname{Im}\Ll_e=H$
and $\Ll_e$ is skew-symmetric.
Consequently, there exists
$\theta\in\R\setminus\{0\}$ such that
\[
\Ll_ea=\theta t,\qquad
\Ll_eb=-\theta w.
\]
After replacing $e$ by $\theta^{-1}e$
and $f$ by $\theta f$, we obtain
\begin{equation}\label{eq:Le-normal}
\Ll_ea=t,\qquad
\Ll_eb=-w,\qquad
\Ll_e(F\oplus\R f)=0.
\end{equation}
By \eqref{eq:center-pairing} and the skew-symmetry of $\mathrm L_a$,
\[
\langle[a,b],e\rangle=-2\langle\mathrm L_ea,b\rangle=-2,\qquad
\langle\mathrm L_ab,e\rangle=-\langle b,\mathrm L_ea\rangle=-1 .
\]

\ssbegin{Lemma}\label{lem-HH-zero}
We have $H\cdot H=0$, and consequently $J\cdot J=0$.
\end{Lemma}

\begin{proof}
Put $c=\lambda(t)$ and suppose that $c\neq0$.
By Lemma~\ref{lem-normal} and the centrality of $e$, we have
$\Ll_w(J)=0$, $\Ll_t(w)=\Ll_t(e)=0$, and
$\Ll_tt=cw$. By Lemma~\ref{lem-Fproperties}, for every $u\in E$, we may write
$
\Ll_wu=A(u)w+B(u)t+C(u)e,$ where $A,B,C$ are linear forms on $E$.
Since $[w,t]=0$, flatness gives $[\Ll_w,\Ll_t]=0$. Applying this identity to $u\in E$ and taking the $w$-component yields
$cB(u)=0$. Since $c\neq0$, we obtain $B=0$.

As $\Rr_w=0$, we have
$[u,w]=-\Ll_wu=-A(u)w-C(u)e$.
Since $\mathfrak g$ is nilpotent, the restriction
of $\operatorname{ad}_u$ to the invariant subspace
$\operatorname{span}\{w,e\}$ is nilpotent.
Consequently, $A(u)=0$ for all $u\in E$.
Thus
$
\Ll_wu=C(u)e,$ for all $u\in E$.

Since $E$ is positive definite, there exists
$\eta \in E$ such that $C(u)=\langle \eta ,u\rangle$
for all $u\in E$. The skew-symmetry of
$\Ll_w$ then gives, for some
$\alpha,\beta,\gamma\in\mathbb R$,
\[
\begin{aligned}
\Ll_wa=\alpha t+\beta e, \quad
\Ll_wb=-\alpha w+\gamma e, \quad
\Ll_wf=-\eta -\beta w-\gamma t.
\end{aligned}
\]
Since $\Rr_w=0$, we have
$[b,w]=\alpha w-\gamma e$.
The restriction of $\operatorname{ad}_b$
to $\operatorname{span}\{w,e\}$ is nilpotent,
which implies $\alpha=0$.

Hence $\Ll_wa=\beta e$ and
$\Ll_wb=\gamma e$. Since $\Rr_w=0$,
we obtain $[w,a]=\beta e$. By flatness,
$[\Ll_w,\Ll_a]=\beta\Ll_e$. Applying this
identity to $b$ gives
$
\Ll_w(\Ll_ab)-\Ll_a(\Ll_wb)=\beta\Ll_eb.$ Recall that $\langle\Ll_ab,e\rangle=-1$.
Since $\langle e,f\rangle=1$, we may write
$\Ll_ab=-f+v$, where
$v\in F+\operatorname{span}\{a,b\}$.
Using $\Ll_w(F)\subseteq J$,
$\Ll_wa=\beta e$, and $\Ll_wb=\gamma e$,
we obtain
\[
\operatorname{pr}_E(\Ll_w\Ll_ab)
=-\operatorname{pr}_E(\Ll_wf)=\eta , 
\]
where $\operatorname{pr}_E$ denotes the projection
onto $E$ with respect to the decomposition
$\g=J\oplus E\oplus\operatorname{span}\{a,b,f\}$.

On the other hand,
$\Ll_a\Ll_wb=\gamma\Ll_ae=\gamma t\in J$,
while $\beta\Ll_eb=-\beta w\in J$.
Taking the $E$-component of the preceding
identity therefore gives $\eta =0$.
Consequently, $\Ll_w(E)=0$. Together with
$\Ll_w(J)=0$ and $F=J\oplus E$, this yields
$
\Ll_w(F)=0.
$

Next, the skew-symmetry of $\Ll_t$ gives
$\Ll_ta=-cb+q$ for some $q\in F$.
Applying $[\Ll_t,\Ll_w]=0$ to $a$, and using
$\Ll_w(F)=0$, we obtain
\[
0=\Ll_t(\Ll_wa)-\Ll_w(\Ll_ta)
=\beta\Ll_te+c\Ll_wb-\Ll_wq
=c\gamma e.
\]
Since $c\neq0$, it follows that $\gamma=0$.

Thus $\Ll_wf=-\beta w$. Since $\Rr_w=0$,
we have $[f,w]=\beta w$. The nilpotence
of $\operatorname{ad}_f$ implies $\beta=0$.
Therefore $\Ll_w=0$. As $\Rr_w=0$, we obtain
$0\neq w\in Z\cap Z^\perp
=S=\mathbb Re$, contradicting
$S\cap H=0$.  Hence $c=0$, and Lemma~\ref{lem-normal} implies
$H\cdot H=0$. Since
$e\cdot J=J\cdot e=0$, we conclude that
$J\cdot J=0$.
\end{proof}



We now introduce a family of linear maps that
will be used in the subsequent lemmas.
For each $h\in H$, define
$T_h:\g\to E$ by $
T_h(x)=\operatorname{pr}_E(\Ll_hx)$, for all $x\in\g$, where $\operatorname{pr}_E$ denotes the projection
onto $E$ with respect to the decomposition
$\g=J\oplus E\oplus\operatorname{span}\{a,b,f\}$.

By Lemma~\ref{lem-HH-zero} and the centrality
of $e$, we have $\Ll_h(J)=0$ for every $h\in H$.
Since $\Ll_h$ is skew-symmetric, it follows that
$\Ll_h(\g)\subseteq J^\perp=F$.
Moreover, Lemma~\ref{lem-Fproperties} implies
that $T_h(F)=0$.

Since $\operatorname{Im}\Ll_e=H\subseteq J$,
we also have $\operatorname{pr}_E\circ\Ll_e=0$.
We therefore set $T_e=0$ and extend the
assignment $h\mapsto T_h$ linearly to
$J=\R e\oplus H$.

Our aim is to prove that $T_h=0$ for every
$h\in H$, or equivalently, that
$\Ll_h(\g)\subseteq J$ for every $h\in H$.

Finally, observe that $\lambda(J)=0$.
Indeed, Lemma~\ref{lem-HH-zero} gives
$h\cdot t=0$ for every $h\in H$, while
$e\cdot t=0$ since $t\in H\subseteq\ker\Ll_e$.
Thus $\lambda$ vanishes on both $H$ and
$\R e$, and hence on $J$.

\ssbegin{Lemma}\label{lem-Th-vanishing}
There exists a nonzero $h\in H$ such that
$T_h(a)=T_h(b)=0$. Moreover, $h$ can be
chosen to be either $w$ or $t+kw$ for some
$k\in\mathbb R$.
\end{Lemma}

\begin{proof}
Set
$
A=T_w(a),\; B=T_w(b),\;
D=T_t(a),$ and  $G=T_t(b)$. For every $u\in E$, the skew-symmetry of the left multiplications and Lemma~\ref{lem-Fproperties} give
\[
\begin{aligned}
w\cdot u
&=-\langle A,u\rangle w
  -\langle B,u\rangle t+\alpha(u)e,\esp
t\cdot u
=-\langle D,u\rangle w
  -\langle G,u\rangle t+\beta(u)e,
\end{aligned}
\]
where $\alpha,\beta$ are linear forms on $E$.

Since $J\cdot E\subseteq J$ and $J$ is a
left ideal, the subspace $J$ is invariant
under $\operatorname{ad}_u$ for every $u\in E$.
Moreover, $\mathbb Re$ is also invariant,
since $e$ is central. The endomorphism
induced by $\operatorname{ad}_u$ on
$J/\mathbb Re$, with respect to the basis
$(w+\mathbb Re,t+\mathbb Re)$, has matrix
\[
M_u=
\begin{pmatrix}
\langle A,u\rangle
&
\lambda(u)+\langle D,u\rangle\\
\langle B,u\rangle
&
\langle G,u\rangle
\end{pmatrix}.
\]
Since $\g$ is nilpotent, $M_u$ is nilpotent.
Thus $\operatorname{tr}M_u=\det M_u=0$
for all $u\in E$. The trace condition gives
$G=-A$, while the determinant condition yields
\begin{equation}\label{eq:ABDG}
\langle A,u\rangle^2
+\langle B,u\rangle
\bigl(\lambda(u)+\langle D,u\rangle\bigr)
=0.
\end{equation}

If $B=0$, equation~\eqref{eq:ABDG} gives
$\langle A,u\rangle^2=0$ for every $u\in E$.
Hence $A=0$, and we may take $h=w$.

Suppose now that $B\neq0$.
For every $u\in B^\perp\cap E$,
equation~\eqref{eq:ABDG} gives
$\langle A,u\rangle=0$. Thus
$A\in(B^\perp)^\perp=\mathbb RB$,
and there exists $k\in\mathbb R$ such that
$A=kB$.

Let $p\in E$ be the unique vector satisfying
$\lambda(u)=\langle p,u\rangle$ for all
$u\in E$. Substituting $A=kB$ into
\eqref{eq:ABDG}, we obtain
\[
\langle B,u\rangle
\langle D+p+k^2B,u\rangle=0
\]
for all $u\in E$. Since $B\neq0$, the
linear form represented by $D+p+k^2B$
vanishes on the nonempty open set
$\{u\in E:\langle B,u\rangle\neq0\}$.
It therefore vanishes identically, and hence
\begin{equation}\label{eq:DpB}
D+p=-k^2B.
\end{equation}

For every $v\in H$ and $x\in\g$, we have
$[v,x]-T_v(x)\in J$. Indeed,
$\Ll_vx\in F=J\oplus E$ and
$\Rr_vx\in H\subseteq J$.
Since $\lambda$ vanishes on
$[\g,\g]+J$, it follows that
\[
\lambda(T_v(x))=0.
\]
Taking $(v,x)=(t,a)$ and $(v,x)=(w,b)$,
we obtain
$
\langle p,D\rangle
=\langle p,B\rangle=0$.  Taking the scalar product of
\eqref{eq:DpB} with $p$ gives
$\langle p,p\rangle=0$.
Since $E$ is positive definite, we conclude
that $p=0$. Consequently,
\[
D=-k^2B,\qquad G=-A=-kB.
\]

Finally, let $h=t+kw$. By the linearity
of $T$ in its first argument,
\[
\begin{aligned}
T_h(a)&=D+kA=-k^2B+k^2B=0,\esp
T_h(b)=G+kB=-kB+kB=0.
\end{aligned}
\]
Since $(w,t)$ is a basis of $H$, we have
$h\neq0$, which completes the proof.
\end{proof}

\ssbegin{Lemma}\label{lem-Th-zero}
Let $h\in H$ be the nonzero vector obtained
in Lemma~\ref{lem-Th-vanishing}. Then
$T_h=0$, or equivalently,
$\Ll_h(\g)\subseteq J$.
\end{Lemma}

\begin{proof}
Put $C=T_h(f)$. For every $v\in H$,
we have $[h,v]=0$, since $H$ is abelian.
Thus flatness gives $[\Ll_h,\Ll_v]=0$. By Lemma~\ref{lem-Th-vanishing}, $\Ll_ha,\Ll_hb\in J$.
Moreover, Lemma~\ref{lem-HH-zero} implies $\Ll_v(J)=\Ll_h(J)=0$. Applying $[\Ll_h,\Ll_v]=0$ to $a$ gives
$
\Ll_h(\Ll_va)=\Ll_v(\Ll_ha)=0.$ Since $\Ll_va\in F=J\oplus E$, we may
write $\Ll_va=T_v(a)+j_a$, where
$j_a\in J$. As $\Ll_h(J)=0$, we obtain
$\Ll_h(T_v(a))=0$. The same argument
applied to $b$ yields
$\Ll_h(T_v(b))=0$.

By the skew-symmetry of $\Ll_h$,
for $x=a,b$ we have
\[
0=\langle\Ll_h(T_v(x)),f\rangle
=-\langle T_v(x),\Ll_hf\rangle.
\]
Since $\Ll_hf\in F=J\oplus E$ and
$T_v(x)\in E$ is orthogonal to $J$,
the last expression equals
$-\langle T_v(x),C\rangle$. Hence
\begin{equation}\label{eq:C-orthogonality}
\langle C,T_v(a)\rangle
=\langle C,T_v(b)\rangle=0
\end{equation}
for every $v\in H$.

Next, since $\Ll_ha\in J$ and
$\Rr_ha\in H\subseteq J$ by Lemma~\ref{lem-Fproperties},
we have
$[h,a]=\Ll_ha-\Rr_ha\in J$.
Flatness gives
\[
\Ll_{[h,a]}b
=\Ll_h(\Ll_ab)-\Ll_a(\Ll_hb).
\]
As $\Ll_hb\in J$ and $J$ is a left
ideal, we have $\Ll_a(\Ll_hb)\in J$.

By Lemma~\ref{lem-normal},
$\langle\Ll_ab,w\rangle
=0$ and we have $\langle\Ll_ab,t\rangle=-\langle b,\Ll_a t\rangle=-\langle b,\lambda(a) w\rangle=0$.
Moreover, \eqref{eq:Le-normal} gives
$\langle\Ll_ab,e\rangle=-1$.
Since the vectors $a,b,f$ are dual
to $w,t,e$, respectively, these
equalities show that the components
of $\Ll_ab$ along $a,b,f$ are
$0,0,-1$. Therefore
\[
\Ll_ab=-f+u_0,\quad \text{ where } u_0\in F.
\]
Since $\Ll_h(F)\subseteq J$ by
Lemma~\ref{lem-Fproperties}, we obtain
\[
\operatorname{pr}_E(\Ll_h\Ll_ab)
=-\operatorname{pr}_E(\Ll_hf)=-C.
\]
Taking the $E$-component of the
preceding flatness identity gives
\[
T_{[h,a]}(b)=-C.
\]
Now $[h,a]\in J=\mathbb R e\oplus H$. Thus there exist $s_1,s_2\in\mathbb R$
such that $[h,a]-s_1w-s_2t\in\mathbb R e$. Since $T_e=0$ and $T$ is linear
in its first argument, we obtain
$
-C=s_1T_w(b)+s_2T_t(b).
$ Hence
\[
C\in\operatorname{span}
\{T_w(b),T_t(b)\}.
\]
On the other hand, taking $v=w$
and $v=t$ in
\eqref{eq:C-orthogonality} gives
\[
\langle C,T_w(b)\rangle
=\langle C,T_t(b)\rangle=0.
\]
Consequently, $\langle C,C\rangle=0$.
Since $E$ is positive definite,
we conclude that $C=0$.

Finally, Lemma~\ref{lem-Fproperties} gives $T_h(F)=0$,
while Lemma~\ref{lem-Th-vanishing} gives
$T_h(a)=T_h(b)=0$. Together with
$T_h(f)=C=0$ and the decomposition
$\g=F\oplus\operatorname{span}\{a,b,f\}$,
this implies $T_h=0$.
Therefore $\Ll_h(\g)\subseteq J$.
\end{proof}

\ssbegin{Proposition}\label{prop:J-two-sided}
Under the hypotheses of the preceding lemmas,
and assuming $\Ll_e\neq0$, the subspace
$J=\mathbb Re\oplus H$ is a totally isotropic
two-sided ideal of the Levi-Civita algebra.
\end{Proposition}

\begin{proof}
Suppose that the linear map $H\to\operatorname{Hom}(\g,E)$, $v\mapsto T_v$, is nonzero. By Lemma~\ref{lem-Th-zero}, its kernel is $\R h$, with $h=w$ or $h=t+kw$. For any $x\in\g$, $[h,x]\in J$ because $\Ll_h(\g)\subseteq J$ and $\Rr_h(\g)\subseteq H$. Moreover, $\Ll_{[h,x]}=[\Ll_h,\Ll_x]$ has image contained in $J$, since $\Ll_h(\g)\subseteq J$ and $J$ is a left ideal. Consequently $T_{[h,x]}=0$, and $[h,x]\in\R h\oplus\R e$.  Since $e$ is central and $\ad_x$ is nilpotent on this invariant subspace, it follows that $[h,x]\in\R e$ for all $x\in\g$.

If $h=w$, then $\Rr_h=0$ by Lemma~\ref{lem-normal}.
Thus $\Ll_h=\operatorname{ad}_h$ has image
contained in $\mathbb Re$, so
$\operatorname{rank}\Ll_h\leq1$.
Since $\Ll_h$ is skew-symmetric, its rank
is even. Hence $\Ll_h=0$, by Lemma \ref{skew-sy} and therefore
$h\in Z$.

If $h=t+kw$, then $x\cdot h=\lambda(x)w$. Since $[h,x]\in\R e$, we can write $\Ll_hx=\lambda(x)w+\mu(x)e$ for some linear form $\mu$. Skew-symmetry gives $\lambda(a)=\langle \Ll_ha, a\rangle=0$ and, for all $x\in\g$,
\[
 \lambda(x)=\langle\Ll_hx, a\rangle=-\langle x, \Ll_ha\rangle=-\mu(a)\langle x, e\rangle.
\]
As $\lambda([a,b])=0$ and $\langle [a,b], e\rangle =-2$, we obtain $\mu(a)=0$, hence $\lambda=0$. In this case also $\Rr_h=0$ and $\Ll_h$ has rank at most one, so by Lemma \ref{skew-sy} $\Ll_h=0$ and $h\in Z$.

In either case $0\ne h\in H\cap Z\subseteq H\cap S$, a contradiction. Thus $T_v=0$ for every $v\in H$, and $H\cdot\g\subseteq J$. As $e\cdot\g\subseteq H$ and $J$ is a left ideal, $J$ is a two-sided ideal. Its total isotropy follows from Lemma~\ref{lem-spaces}.
\end{proof}

\ssbegin{Lemma}\label{lem-obstruction-three-dimensional}
Under the hypotheses of the preceding lemmas,
assume that $\Ll_e\neq0$, and let
$J=\mathbb Re\oplus H$ and $F=J^\perp$.
If $J$ is a two-sided ideal of the Levi-Civita algebra, then $S\cap H\neq\{0\}$.
\end{Lemma}

\begin{proof}
Suppose, for a contradiction, that
$S\cap H=\{0\}$ and $\Ll_e\neq0$.
By Proposition~\ref{prop:J-two-sided},
the subspace $J=\mathbb Re\oplus H$
is a totally isotropic two-sided ideal
of the Levi-Civita algebra. Put $F=J^\perp$. Let $(w,t)$ be the basis of $H$ given
by Lemma~\ref{lem-normal}. In particular,
$x\cdot w=0$ for every $x\in\g$,
so $\Rr_w=0$.

Since $J$ is a totally isotropic
two-sided ideal, for all $j\in J$,
$u\in F$ and $x\in\g$, the
skew-symmetry of $\Ll_j$ gives
\[
\langle j\cdot u,x\rangle
=-\langle u,j\cdot x\rangle=0,
\]
because $j\cdot x\in J$ and
$u\in J^\perp$. By non-degeneracy,
we obtain $J\cdot F=0$, and hence
$\Ll_w(F)=0$.

Since $\Ll_w$ is skew-symmetric
and vanishes on $F$, we have
$\Ll_w(\g)\subseteq F^\perp=J$.
Moreover, Lemma~\ref{lem-HH-zero} gives
$\Ll_w(J)=0$. Using the decomposition
$
\g=J\oplus E
\oplus\operatorname{span}\{a,b,f\},
$ together with
$\langle w,a\rangle
=\langle t,b\rangle
=\langle e,f\rangle=1$,
the skew-symmetry of $\Ll_w$ yields
\begin{equation}\label{eq:Lw-obstruction}
\mathrm L_wa=\sigma_1t+\sigma_2e,\qquad
\mathrm L_wb=-\sigma_1w+\sigma_3e,\qquad
\mathrm L_wf=-\sigma_2w-\sigma_3t
\end{equation}
for some $\sigma_1,\sigma_2,\sigma_3\in\mathbb R$.

We first show that $\Ll_bb\in F$.
By Lemma~\ref{lem-normal} and the centrality of $e$,
\[
\Ll_bw=0,\qquad
\Ll_bt=\lambda(b)w,\qquad
\Ll_be=\Ll_eb=-w.
\]
The skew-symmetry of $\Ll_b$ gives
\[
\langle\Ll_bb,w\rangle
=\langle\Ll_bb,t\rangle
=\langle\Ll_bb,e\rangle=0.
\]
Thus $\Ll_bb\in J^\perp=F$.

Since $\mathrm R_w=0$, we have $[w,b]=\mathrm L_wb=-\sigma_1w+\sigma_3e$.
By flatness,
\[
[\mathrm L_w,\mathrm L_b]=\mathrm L_{[w,b]}=-\sigma_1\mathrm L_w+\sigma_3\mathrm L_e .
\]
Applying this identity to $b$, and using $\mathrm L_bb\in F$,
$\mathrm L_w(F)=0$, $\mathrm L_bw=0$ and $\mathrm L_be=-w$, we obtain
\[
[\mathrm L_w,\mathrm L_b]b=\mathrm L_w(\mathrm L_bb)-\mathrm L_b(\mathrm L_wb)
=-\mathrm L_b(-\sigma_1w+\sigma_3e)=\sigma_3w .
\]
On the other hand, since $\mathrm L_eb=-w$, we have
\[
(-\sigma_1\mathrm L_w+\sigma_3\mathrm L_e)b
=-\sigma_1(-\sigma_1w+\sigma_3e)-\sigma_3w
=(\sigma_1^2-\sigma_3)w-\sigma_1\sigma_3e .
\]
Consequently,
\[
\sigma_3w=(\sigma_1^2-\sigma_3)w-\sigma_1\sigma_3e .
\]
Since $w$ and $e$ are linearly independent, we obtain $\sigma_1^2=2\sigma_3$
and $\sigma_1\sigma_3=0$. These two relations imply $\sigma_1=\sigma_3=0$.
Therefore
\[
\mathrm L_wa=\sigma_2e,\qquad \mathrm L_wb=0,\qquad \mathrm L_wf=-\sigma_2w .
\]
As $\mathrm R_w=0$, we have $[w,a]=\mathrm L_wa=\sigma_2e$. Flatness gives
\[
[\mathrm L_w,\mathrm L_a]=\sigma_2\mathrm L_e .
\]
Moreover, Lemma~\ref{lem-normal} and
\eqref{eq:Le-normal} imply
\[
\langle\Ll_ab,w\rangle
=\langle\Ll_ab,t\rangle=0,
\qquad
\langle\Ll_ab,e\rangle=-1.
\]
Since $a,b,f$ are dual to
$w,t,e$, respectively, we may write
$\Ll_ab=-f+u_0$ for some $u_0\in F$.

Applying $[\mathrm L_w,\mathrm L_a]=\sigma_2\mathrm L_e$ to $b$, and using
$\mathrm L_w(F)=0$ and $\mathrm L_wb=0$, we obtain
\[
[\mathrm L_w,\mathrm L_a]b=\mathrm L_w(-f+u_0)-\mathrm L_a(0)=\sigma_2w .
\]
However, the right-hand side is $\sigma_2\mathrm L_eb=-\sigma_2w$. Hence
$\sigma_2w=-\sigma_2w$, which implies $\sigma_2=0$.

Thus $\Ll_w$ vanishes on $F$
and on $a,b,f$. Since
$\g=F\oplus\operatorname{span}\{a,b,f\}$,
we conclude that $\Ll_w=0$.
Together with $\Rr_w=0$, this gives
$w\in Z$.

Finally, since $w\neq0$ and
$w\in H\subseteq Z^\perp$, we have
\[
0\neq w\in Z\cap Z^\perp
\cap H=S\cap H,
\]
contrary to our assumption
$S\cap H=\{0\}$.
This completes the proof.
\end{proof}



\noindent\textit{Completion of the proof of Theorem~\ref{thm-main}.}
The cases $r\leq1$, $r=2$ with
$S\cap H\neq\{0\}$, and $r=3$ have
already been treated and yield a nonzero
element $e\in S$ satisfying
$\Ll_e=\Rr_e=0$.

In the remaining case
$\dim H=2$ and $S\cap H=\{0\}$,
write $S=\R e$, where $e\neq0$.

Suppose that $\Ll_e\neq0$.
By Proposition~\ref{prop:J-two-sided},
$J=\R e\oplus H$ is a totally
isotropic two-sided ideal.
Lemma~\ref{lem-obstruction-three-dimensional} then yields
$S\cap H\neq\{0\}$, contradicting
our standing assumption. Consequently, $\Ll_e=0$.
Since $e$ is central,
$\Rr_e=\Ll_e=0$.

Finally, put $I=\mathbb Re$.
Since $e\in S\subseteq Z^\perp$,
then $I$ is totally isotropic.
Moreover, $\Ll_e=\Rr_e=0$ implies
$
\g\cdot I=I\cdot\g=0,$ so $I$ is a two-sided ideal.

For every $x\in\g$ and $u\in I^\perp$,
the skew-symmetry of the left
multiplications gives
\[
\langle x\cdot u,e\rangle
=-\langle u,x\cdot e\rangle=0,\esp \langle u\cdot x,e\rangle
=-\langle x,u\cdot e\rangle=0.
\]
Thus,  $I^\perp$
is also a two-sided ideal, completing
the proof.
\qed

\section{Double extensions of flat
pseudo-Riemannian Lie algebras}\label{S4}

In this section, we prove that every
 flat nilpotent non-abelian
pseudo-Riemannian Lie algebra of
signature $(3,n-3)$, with $n\geq6$,
can be obtained from an abelian Riemannian Lie algebra by three
successive double extensions.

We recall the double extension procedure introduced
by Aubert and Medina \cite{AM}, which provides a
construction of flat pseudo-Riemannian Lie algebras
from lower-dimensional ones.

Let $(\mathfrak b,[\cdot,\cdot]_{\mathfrak b},
\langle\cdot,\cdot\rangle_{\mathfrak b})$
be a flat pseudo-Riemannian Lie algebra,
and let $\cdot$ denote its Levi-Civita product.
Consider a scalar $\mu\in\mathbb R$,
two endomorphisms $D,\xi$ of $\mathfrak b$,
and an element $b_0\in\mathfrak b$. The quadruple $(\mu,D,\xi,b_0)$ is said
to be \emph{admissible} if the following
conditions are satisfied:

\begin{enumerate}
\item[(i)] The map $\xi$ is a $1$-cocycle
for the representation of
$(\mathfrak b,[\cdot,\cdot]_{\mathfrak b})$
given by the left multiplications
of its Levi-Civita product. Equivalently, for all $a,b\in\mathfrak b$, we have 
\begin{equation}\label{eq:de-cocycle}
\xi([a,b]_{\mathfrak b})
=\Ll_a\xi(b)-\Ll_b\xi(a),
\end{equation}

\item[(ii)] The endomorphism $D-\xi$
is skew-symmetric with respect to
$\langle\cdot,\cdot\rangle_{\mathfrak b}$.

\item[(iii)] The endomorphisms $D$ and
$\xi$ satisfy
\begin{equation}\label{eq:de-commutator}
[D,\xi]=\xi^2-\mu\xi-\Rr_{b_0}.
\end{equation}

\item[(iv)] For all $a,b\in\mathfrak b$,
\begin{equation}\label{eq:de-compatibility}
\begin{aligned}
a\cdot\xi(b)-\xi(a\cdot b)
={}&D(a)\cdot b+a\cdot D(b)-D(a\cdot b).
\end{aligned}
\end{equation}
\end{enumerate}

It follows from
\eqref{eq:de-cocycle} and
\eqref{eq:de-compatibility} that
$D$ is a derivation of the Lie algebra
$(\mathfrak b,[\cdot,\cdot]_{\mathfrak b})$. Given an admissible quadruple
$(\mu,D,\xi,b_0)$, consider the
vector space
$
\g=\mathbb Re\oplus\mathfrak b\oplus\mathbb Rd.
$
Equip $\g$ with the symmetric bilinear
form $\langle\cdot,\cdot\rangle$ whose
restriction to $\mathfrak b$ is
$\langle\cdot,\cdot\rangle_{\mathfrak b}$
and which satisfies
\[
\langle e,e\rangle
=\langle d,d\rangle=0,\qquad
\langle e,d\rangle=1,\qquad
\mathfrak b\perp\operatorname{span}\{e,d\}.
\]

The Lie bracket on $\g$ is defined by
\begin{equation}\label{eq:de-bracket}
[d,e]=\mu e,\quad
[d,a]=D(a)-\langle b_0,a\rangle_{\mathfrak b}e,\quad
[a,b]=[a,b]_{\mathfrak b}
+\langle(\xi-\xi^*)(a),b\rangle_{\mathfrak b}e,
\end{equation}
for all $a,b\in\mathfrak b$, where
$\xi^*$ denotes the adjoint of $\xi$
with respect to
$\langle\cdot,\cdot\rangle_{\mathfrak b}$.

These operations make
$(\g,\langle\cdot,\cdot\rangle)$
into a flat pseudo-Riemannian Lie algebra.
It is called the \emph{double extension}
of $\mathfrak b$ determined by
$(\mu,D,\xi,b_0)$.

\ssbegin{Theorem}\label{thm:index-three}
Let $G$ be a nilpotent non-abelian Lie group, equipped with a flat
left-invariant pseudo-Riemannian metric
$\langle\cdot,\cdot\rangle$ of signature $(3,n-3)$, where $n\geq 6$. Then $(\g,\langle\cdot,\cdot\rangle)$ is a
double extension of a flat 
pseudo-Riemannian nilpotent Lie algebra of signature
$(2,n-4)$ by means of $(0, D, \xi, b_0)$, where $D$ is a nilpotent derivation.
\end{Theorem}

\begin{proof}
By Theorem~\ref{thm-main}, there exists
a nonzero element $e\in Z\cap Z^\perp$
such that $I=\mathbb Re$ is a one-dimensional
totally isotropic two-sided ideal with respect
to the Levi-Civita product. Moreover,
$I^\perp$ is also a two-sided ideal.  By the double extension theorem of
Aubert and Medina \cite{AM},
$(\g,\langle\cdot,\cdot\rangle)$ is a
double extension of a flat
pseudo-Riemannian Lie algebra
$(\mathfrak b,\langle\cdot,\cdot\rangle_{\mathfrak b})$
of signature $(2,n-4)$, determined by
an admissible quadruple $(\mu,D,\xi,b_0)$.

Since $e$ is central, we have $\mu=0$.
Moreover, $\mathfrak b$ is isomorphic,
as a Lie algebra, to $I^\perp/I$.
As $\g$ is nilpotent, so is $\mathfrak b$. Thus $\g$ is a double extension of a
flat nilpotent pseudo-Riemannian Lie algebra
of signature $(2,n-4)$, determined by
an admissible quadruple $(0, D,\xi,b_0)$.

Moreover, $D$ is induced by
$\operatorname{ad}_d$ on
$I^\perp/I$. Since $\g$ is
nilpotent, $\operatorname{ad}_d$
is nilpotent, and hence so is $D$.
\end{proof}

\ssbegin{Corollary}\label{cor:successive-double-extensions}
Let $G$ be a  nilpotent non-abelian Lie group, equipped with a flat
left-invariant pseudo-Riemannian metric
$\langle\cdot,\cdot\rangle$ of signature $(3,n-3)$, where $n\geq 6$. Then $(\g,\langle\cdot,\cdot\rangle)$ can be
obtained by successive double extensions
starting from an abelian Riemannian Lie algebra.
\end{Corollary}

\begin{proof}
By Theorem~\ref{thm:index-three},
$(\g,\langle\cdot,\cdot\rangle)$ is a double
extension of a flat nilpotent
pseudo-Riemannian Lie algebra
$(\g_1,\langle\cdot,\cdot\rangle_1)$
of signature $(2,n-4)$.

By the result of Boucetta and Lebzioui
\cite{BL}, the latter is obtained by a
double extension of a flat Lorentzian
nilpotent Lie algebra
$(\g_2,\langle\cdot,\cdot\rangle_2)$
of signature $(1,n-5)$; if $\g_1$ is
abelian, this holds trivially, with $D=\xi=0$ and $b_0=0$.

Applying the result of Aubert and Medina
\cite{AM}, we obtain that
$(\g_2,\langle\cdot,\cdot\rangle_2)$
is itself a double extension of a flat
Riemannian nilpotent Lie algebra
$(\g_3,\langle\cdot,\cdot\rangle_3)$
of dimension $n-6$; if $\g_2$ is
abelian, this holds trivially.

Milnor's theorem~\cite{milnor}
implies that $\g_3$ is abelian.
Consequently, $\g$ can be obtained
from an abelian Riemannian Lie
algebra through three successive
double extensions.
\end{proof}

We now illustrate the preceding theorem by
presenting three explicit examples of flat
pseudo-Riemannian nilpotent  Lie algebras
obtained by double extension.

\ssbegin{Example}\label{ex:double-extension-1}
Let $\mathfrak b=\R^4$ be the abelian Lie
algebra with basis $(e_1,e_2,e_3,e_4)$,
endowed with the pseudo-Riemannian metric
of signature $(2,2)$ defined by (where all other pairings 
being zero)
\[
\langle e_1,e_4\rangle_{\mathfrak b}
=\langle e_2,e_3\rangle_{\mathfrak b}=1.
\]

Consider the endomorphisms $D,\xi$ of
$\mathfrak b$ defined by
\[
\begin{aligned}
D(e_1)&=D(e_2)=0,  &D(e_3)&=2e_1,
 &D(e_4)&=-e_2+2e_3,\\
\xi(e_1)&=0, & \xi(e_2)&=\xi(e_3)=e_1,
& \xi(e_4)&=e_3.
\end{aligned}
\]
A direct computation shows that
$(0,D,\xi,0)$ is an admissible quadruple. Its double extension is precisely the metric Lie algebra of
Example~\ref{ex:degenerate-center}, after identifying $e$ with $p$.

\end{Example}

\ssbegin{Example}\label{ex:double-extension-2}
Let $\mathfrak b$ be the four-dimensional Lie
algebra with basis $(f,u,v,h)$ and nonzero
Lie bracket
$
[h,v]=u.
$ 
Endow $\mathfrak b$ with the pseudo-Riemannian
metric of signature $(2,2)$ defined by
\[
\langle f,h\rangle_{\mathfrak b}
=\langle u,v\rangle_{\mathfrak b}=1,
\]
all other pairings between basis vectors
being zero. This metric is flat, and the
nonzero Levi-Civita products are
$
v\cdot v=f,\; v\cdot h=-u.
$ Consider the endomorphisms $D,\xi$ of
$\mathfrak b$ defined by
\[
\begin{aligned}
\xi(f)&=u, & \xi(u)&=0,
& \xi(v)&=f+h, & \xi(h)&=f,\\
D(f)&=2u, & D(u)&=0,
& D(v)&=f, & D(h)&=f.
\end{aligned}
\]
A direct computation shows that
$(0,D,\xi,0)$ is an admissible quadruple.

The corresponding double extension is
$\g=\R e\oplus\mathfrak b\oplus\R d$,
equipped with the metric extending that
of $\mathfrak b$ by
\[
\langle e,d\rangle=1,\quad
\langle e,e\rangle=\langle d,d\rangle=0,
\quad
\mathfrak b\perp\operatorname{span}\{e,d\}.
\]
Its nonzero Lie brackets are
\[
[d,f]=2u,\quad
[d,v]=f,\quad
[d,h]=f,\quad
[h,v]=u-e.
\]
Thus $\g$ is a six-dimensional flat
nilpotent pseudo-Riemannian Lie algebra
of signature $(3,3)$.
\end{Example}

\ssbegin{Example}\label{ex:double-extension-3}
Let $\mathfrak b$ be the four-dimensional
filiform Lie algebra with basis
$(x_1,x_2,x_3,x_4)$ and nonzero Lie brackets
\[
[x_1,x_2]=x_3,\qquad [x_1,x_3]=x_4.
\]
Endow $\mathfrak b$ with the pseudo-Riemannian
metric of signature $(2,2)$ defined by
\[
\langle x_1,x_4\rangle_{\mathfrak b}
=\langle x_2,x_3\rangle_{\mathfrak b}=1,
\]
all other pairings between basis vectors
being zero. This metric is flat, and the
nonzero Levi-Civita products are
\[
\begin{aligned}
x_1\cdot x_1=-x_2,\;
x_1\cdot x_3=x_4,\;
x_2\cdot x_1=-x_3,\;
x_2\cdot x_2=x_4.
\end{aligned}
\]
Consider the endomorphisms $D,\xi$ of
$\mathfrak b$ defined by
\[
\begin{aligned}
\xi(x_1)&=-x_2+x_3,\;
\xi(x_2)=0,\;
\xi(x_3)=x_4,\;
\xi(x_4)=0,
\end{aligned}
\]
and
\[
D(x_1)=x_3,\quad
D(x_2)=D(x_3)=D(x_4)=0.
\]
Set $b_0=2x_3$.

A direct computation shows that  $(0,D,\xi,b_0)$ is an admissible
quadruple. 

The corresponding double extension is
$\g=\R e\oplus\mathfrak b\oplus\R d$,
equipped with the metric extending that
of $\mathfrak b$ by
\[
\langle e,d\rangle=1,\qquad
\langle e,e\rangle=\langle d,d\rangle=0,
\qquad
\mathfrak b\perp\operatorname{span}\{e,d\}.
\]
Its nonzero Lie brackets are
\[
\begin{aligned}
[x_1,x_2]=x_3+e,\; [x_1,x_3]=x_4-2e,\;
[d,x_1]=x_3,\;
[d,x_2]=-2e.
\end{aligned}
\]
Consequently, $\g$ is a six-dimensional
flat nilpotent pseudo-Riemannian Lie algebra
of signature $(3,3)$. 
\end{Example}

\textbf{Disclosures}. No conflict of interest. Data were not used to support the
findings of this study. The authors used the generative AI tool Claude (Anthropic, model Claude
Fable~5.2) in preparing this paper, as follows: (i) to check the proofs and
the consistency of the manuscript; (ii) to find, by symbolic computation, the
admissible quadruples of the examples given at the end of the paper; (iii) to improve the wording of the abstract and of the introduction. All statements and proofs have been verified by the authors, who take full responsibility for the content.


\end{document}